\documentclass[onefignum,onetabnum]{siamart220329}

\usepackage{amssymb}
\usepackage{booktabs}
\usepackage{enumitem}
\usepackage{algorithm}
\usepackage{algpseudocode}

\newsiamremark{remark}{Remark}

\newcommand{\R}{\mathbb{R}}
\newcommand{\C}{\mathbb{C}}
\newcommand{\norm}[1]{\left\|#1\right\|}
\newcommand{\dist}{\operatorname{dist}}
\newcommand{\range}{\operatorname{range}}

\newcommand{\reshape}{\operatorname{reshape}}
\newcommand{\fov}{W}
\newcommand{\tr}{^{\mathsf T}}
\newcommand{\TT}{\mathrm{TT}}
\newcommand{\tol}{\tau}
\newcommand{\eshift}{\varepsilon_{\mathrm{s}}}
\newcommand{\crr}{\operatorname{cr}}
\newcommand{\cV}{\mathcal{V}}
\newcommand{\cX}{\mathcal{X}}
\newcommand{\cF}{\mathcal{F}}
\newcommand{\cA}{\mathcal{A}}
\newcommand{\Pe}{\mathrm{Pe}}
\newcommand{\SMtheory}{SM1}    
\newcommand{\SMproblems}{SM2}  
\newcommand{\SMspd}{SM3}       
\newcommand{\SMparallel}{SM4}  
\newcommand{\SMnonnormal}{SM5} 

\title{A parallel factored ADI method for Sylvester tensor equations in the tensor-train format
\thanks{Submitted to the editors \today. \funding{T. Shi acknowledges support provided by the Director, Office of Science, Office of Advanced Scientific Computing Research, of the U.S. Department of Energy under Contract No. DE-AC02-05CH11231. This research used resources of the National Energy Research Scientific Computing Center (NERSC), a Department of Energy User Facility using NERSC award under the Contract No. DE-AC02-05CH11231.}}}
\author{Tianyi Shi\thanks{Applied Mathematics and Computational Research Division, Lawrence Berkeley National Laboratory, Berkeley, CA 94720.}}
\headers{A parallel solver for Sylvester tensor equations}{T. Shi}

\begin{document}
\maketitle

\begin{abstract}
We consider linear systems whose coefficient matrix is the Kronecker sum of $d$ matrices $A_1,\dots,A_d$ and whose right-hand-side is given in the tensor-train (TT) format. Such Sylvester tensor equations arise from the discretization of separable differential operators in $d$ dimensions. We propose TT-fADI, a direct method that constructs the TT cores of the solution in a single sweep over the dimensions. At each stage, the method solves a Sylvester equation restricted to the subspace of the cores already computed, and it keeps an orthonormal basis of the rational Krylov space generated by the factored alternating direction implicit (fADI) method with Zolotarev shifts. The shifted linear systems of a stage are independent, so they can be solved simultaneously on a distributed memory machine. We show that the sweep is a sequence of nested Galerkin projections. For symmetric positive definite operators, this leads to an energy norm error bound that involves neither the condition number of the system nor an accumulation over the dimensions beyond a factor $\sqrt{d}$. For non-normal operators, we select complex shifts that resolve the gap between the fields of values, with which a single sweep is as accurate as in the symmetric case. We implement the algorithm for sparse $A_1,\dots,A_d$ on top of SuperLU\_DIST and test it with up to $24$ dimensions. In serial, TT-fADI is faster than the alternating minimal energy method at comparable TT ranks, and in parallel, it scales to $4096$ processes on problems with up to $10^{18}$ unknowns.
\end{abstract}

\begin{keywords}
tensor-train, Sylvester tensor equation, Kronecker sum, alternating direction implicit method, rational Krylov subspace, Galerkin projection, Zolotarev number
\end{keywords}
\begin{MSCcodes}
15A69, 65F50, 65F99, 65Y05
\end{MSCcodes}

\section{Introduction}
\label{sec:introduction}

Many problems in computational science lead to linear systems that couple $d$ one-dimensional operators through a Kronecker sum,
\begin{equation}\label{eq:sys}
\cA x = f,\qquad \cA := A_d\oplus \cdots\oplus A_1 = \sum_{k=1}^{d} I_{n_d}\otimes\cdots\otimes I_{n_{k+1}}\otimes A_k\otimes I_{n_{k-1}}\otimes\cdots\otimes I_{n_1},
\end{equation}
where $A_k\in\R^{n_k\times n_k}$ and $I_n$ denotes the identity matrix of size $n$. Such systems arise from discretizations of separable differential operators on tensor product grids, including the Poisson and heat equations, convection--diffusion equations with separable coefficients, parametric and stochastic elliptic problems~\cite{khoromskij2011tensor,kressner2011low}, and Fokker--Planck and kinetic equations~\cite{dolgov2012fast,einkemmer2025review,guo2024conservative}. If we reshape the unknown $x$ and the right-hand-side (RHS) $f$ into tensors $\cX,\cF\in\R^{n_1\times\cdots\times n_d}$, then \cref{eq:sys} is a Sylvester tensor equation:
\begin{equation}\label{eq:sys_ten}
\mathcal{X} \times_1 A_1 +\cdots + \mathcal{X}\times_d A_d = \mathcal{F},
\end{equation}
where $\times_k$ is the mode-$k$ product between a tensor and a matrix. When $d=2$, it is known as a Sylvester (matrix) equation $A_1X+XA_2\tr=F$. The system has $\prod_{k=1}^{d}n_k$ unknowns, so its size scales exponentially with the dimension $d$. This is often referred to as ``the curse of dimensionality'', and it rules out any method that stores $x$ entry by entry, even for moderate $d$. A common way to alleviate this is to represent $\cX$ and $\cF$ in a low rank tensor format~\cite{kolda2009tensor,grasedyck2013literature,hackbusch2012tensor,bachmayr2016tensor}, such as the canonical polyadic~\cite{hitchcock1927expression}, Tucker~\cite{delathauwer2000multilinear}, hierarchical Tucker~\cite{hackbusch2009new,grasedyck2010hsvd}, and tensor-train (TT)~\cite{oseledets2011tensor} formats. In this paper, we use the TT format, since its storage cost is linear in both $d$ and the mode sizes, and its algorithms rely on matrix computations with the flattened tensor.

Low rank formats are useful for \cref{eq:sys,eq:sys_ten} because the solution inherits low rank structure from the RHS. One line of work approximates the inverse of a Kronecker sum by a short sum of Kronecker products, which follows from the approximation of $1/x$ by exponential sums~\cite{grasedyck2004existence,braess2005approximation,hackbusch2006low,hackbusch2005hierarchical,khoromskij2009tensor}. This shows that the ranks of the solution grow only logarithmically with the accuracy and with the condition number of $\cA$, and further approximability results are available for general operator equations and elliptic problems~\cite{kressner2016low,dahmen2016tensor}. A second line of work exploits displacement structure. For $d=2$, the singular values of the solution of a Sylvester equation with a low rank RHS decay geometrically~\cite{penzl2000eigenvalue,antoulas2002decay,baker2015fast}, and can be bounded explicitly by Zolotarev numbers~\cite{beckermann2017singular,beckermann2019bounds,townsend2018singular}. Since every unfolding of \cref{eq:sys_ten} is a Sylvester matrix equation, the same argument bounds the TT ranks of $\cX$ by those of $\cF$ and Zolotarev numbers~\cite{shi2021compressibility}.

For $d=2$, there is a mature collection of solvers that exploit this structure~\cite{simoncini2016computational,benner2013numerical}. Dense problems of moderate size are solved by the Bartels--Stewart algorithm~\cite{bartels1972solution} or by fast diagonalization~\cite{lynch1964direct}. For large and structured coefficient matrices, one major family of solvers is the alternating direction implicit (ADI) method~\cite{wachspress1988iterative,wachspress2013adi}. Its convergence is governed by a rational approximation problem of Zolotarev~\cite{zolotarev1877application,gonchar1969zolotarev,lebedev1977zolotarev}, whose solution provides optimal shift parameters when the spectra are contained in two disjoint real intervals. The low rank variants of ADI~\cite{penzl2000cyclic,li2002low}, in particular the factored ADI (fADI)~\cite{benner2009adi}, assume the RHS is low rank, compute the solution directly in factored form, and extend to complex shifts in real arithmetic~\cite{benner2013efficient}. Another dominant family of Sylvester equation solvers consists of projection methods, which compute a Galerkin approximation on extended or rational Krylov subspaces~\cite{ruhe1984rational,simoncini2007new,druskin2011adaptive,guttel2013rational}. The two families are closely related. The column space of the ADI iterate is a rational Krylov space whose poles are the ADI shifts~\cite{li2002low,flagg2013adi}, and the ADI iterate coincides with the Galerkin approximation on this space for a particular choice of the shifts~\cite{flagg2013adi}. Hence, for the same shifts, an ADI method and a rational Krylov subspace method use the same subspace and the same number of shifted linear systems, and they differ in how the basis is computed and in how the approximation is selected within the subspace. For symmetric problems, the Galerkin approximation is at least as accurate as the ADI iterate in the energy norm~\cite{druskin2011analysis,beckermann2011error}. These methods are also the building blocks of solvers for generalized and rank structured matrix equations~\cite{benner2013low,massei2018solving,kressner2019low}, fast spectral Poisson solvers~\cite{fortunato2020fast}, and matrix equation based solvers for convection--diffusion problems~\cite{palitta2016matrix}. When the coefficient matrices are non-normal, the spectra no longer describe the convergence, and the analysis relies on fields of values~\cite{starke1991optimal,starke1993fields,eiermann1993fields,crouzeix2007numerical,crouzeix2017numerical}.

For $d>2$, existing solvers for \cref{eq:sys,eq:sys_ten} in low rank tensor formats mostly fall into three categories. The first category applies an exponential sum approximation of $\cA^{-1}$ to the RHS~\cite{grasedyck2004existence,khoromskij2009tensor,kazeev2012low}. Every term of the sum is a Kronecker product of matrix exponentials, and an accurate approximation needs more than one hundred terms for the problems considered in this paper, and the summation of these terms requires repeated rank truncations. The second category consists of Krylov subspace methods with low rank truncation, such as the tensor Krylov methods~\cite{kressner2010krylov,kressner2011low}, projection methods~\cite{ballani2013projection}, and TT-GMRES~\cite{dolgov2013ttgmres}. These methods require a preconditioner, which is often again an exponential sum, and the ranks of the intermediate iterates can considerably exceed those of the solution. The third category optimizes the TT cores directly, including the alternating linear scheme~\cite{holtz2012alternating}, the density matrix renormalization group approach~\cite{oseledets2012solution}, the alternating minimal energy (AMEn) method~\cite{dolgov2014alternating}, and Riemannian optimization~\cite{kressner2016preconditioned}. These methods are among the most efficient in practice. They solve a dense or iteratively treated local system for every core in every sweep, but the number of sweeps is not known in advance, and the convergence guarantees for them are local or rely on assumptions on the rank enrichment. 

In contrast, methods that use the structure of \cref{eq:sys_ten} directly are rare. For dense coefficient matrices, recursive blocked algorithms generalize the Bartels--Stewart algorithm to $d>2$ at a cost that grows exponentially with $d$~\cite{chen2020recursive}. An ADI iteration for tensor structured equations in the TT format can be formulated and the convergence for a single shift can be proved~\cite{mach2011towards}. Closest to our work, the constructive proof of the TT rank bound in~\cite{shi2021compressibility} leads to an fADI based solver for three-dimensional Sylvester tensor equations, where the first TT core is obtained from the column space of an fADI iterate, and the remaining two cores are obtained from a projected Sylvester equation. This solver is sequential, and it comes with no error analysis.

In this paper, we propose TT-fADI, a direct method for \cref{eq:sys_ten} with an arbitrary number of dimensions and a RHS in the TT format. The method constructs the TT cores of the solution in a single sweep over the dimensions. For the $k$th dimension, it forms a Sylvester equation of the $k$th unfolding restricted to the subspace spanned by the first $k-1$ cores, and uses an orthonormal (ON) basis of the column space of its fADI iterate as the $k$th core. In view of the relation above, TT-fADI is both an fADI method and a rational Krylov subspace method with ADI shifts. From the fADI method, it takes the shifts, which are known in advance from the Zolotarev problem, together with the error and rank bounds. From the rational Krylov subspace methods, it takes two computational choices. First, we do not run the fADI recurrence, in which every shifted solve requires the result of the previous one. Instead, we compute the same column space from shifted solves that all start from the same RHS, which are independent of each other and can be carried out in parallel~\cite{berljafa2017parallelization}. Second, the approximation within these subspaces is a Galerkin approximation and not the fADI iterate, which is never formed. This costs no accuracy for symmetric problems, and we find it to be considerably more accurate for non-normal ones.

The computational kernel of TT-fADI is the solution of shifted linear systems of the form $(A_k+\sigma I)y=b$. To solve for one TT core, it requires one such system for every ADI shift and every eigenvalue of a small restricted operator. This amounts to several hundred to several thousand systems for all cores. The systems for each core are independent of each other, and each of them has only a few RHSs. The method itself makes no assumption on the structure of $A_k$, and any solver that suits the coefficient matrices can be used for these systems, such as dense factorizations, banded solvers, or fast transforms. In this paper, we focus on large sparse matrices $A_k$, as they arise from discretized differential operators, and we build our implementation on the distributed memory sparse direct solver SuperLU\_DIST~\cite{li2003superlu,li2023newly}.
Our solver has three main benefits: (1) we compute the fill-reducing ordering and the symbolic factorization once for each sparsity pattern and reuse them for all shifts for all cores; (2) we achieve two levels of parallelism, across the shifted systems and inside each factorization;
(3) the factors are distributed in memory, so a single shifted system can exceed the memory available to one process.
Overall, our contributions are
\begin{itemize}[leftmargin=*]
\item \textbf{Algorithm.} We generalize the three-dimensional solver in~\cite{shi2021compressibility} to arbitrary $d$ and redesign it for parallel computation. Instead of the fADI recurrence, we form a rational Krylov basis from independent shifted systems for each core, and the last two cores are obtained from a Galerkin projection. For non-normal coefficient matrices, we use complex shifts on the fields of values, and we show how to select them so that a single sweep is sufficient.
\item \textbf{Distributed memory implementation.} We implement TT-fADI on top of SuperLU\_DIST with two levels of parallelism, a symbolic factorization shared by all shifted systems, and fully distributed TT operations for QR factorizations, projections, and residual computations. For a nine-dimensional Poisson problem with $100^3$ grid points per mode and $10^{18}$ unknowns in total, the solver takes $216$ seconds on $4096$ processes, with a parallel efficiency of $83\%$ from $1024$ to $4096$ processes.
\item \textbf{Error analysis.} We show that the sweep is a sequence of nested Galerkin projections of \cref{eq:sys}. For symmetric positive definite (SPD) operators, this leads to an energy norm error bound in terms of Zolotarev numbers that does not involve the condition number of $\cA$ and that grows at most with $\sqrt{d}$. We extend the bound to the sweep with rank truncation, and we show that the errors of the stages still add without amplification for non-normal operators. We also prove that the number of ADI shifts for each core and the TT ranks are bounded independently of $d$.
\item \textbf{Numerical validation.} We verify the analysis on problems with up to $24$ dimensions. On five test problems with one computing process, TT-fADI is $1.6$ to $11$ times faster than AMEn~\cite{dolgov2014alternating} at comparable TT ranks. For non-normal convection--diffusion problems, a single sweep with the complex shifts reaches the accuracy of the SPD problems.
\end{itemize}

The remainder of the manuscript is organized as follows. \Cref{sec:preliminaries} reviews the tensor notations, the TT format, Zolotarev numbers, and the fADI method. In \cref{sec:algorithm}, we introduce TT-fADI, its variants, and its parallel implementation. \Cref{sec:analysis} contains the error and rank analysis for SPD operators and non-normal operators. Finally, we demonstrate the performance of the method and verify the analysis numerically in \cref{sec:numerics}. The supplementary materials contain the detailed analysis for non-normal operators and additional numerical results.

\section{Notations and preliminaries}
\label{sec:preliminaries}

In this section, we review some tensor notations, the TT format, the Sylvester equations satisfied by the unfoldings of the solution, Zolotarev numbers, and the fADI method.

\subsection{Tensor notations and the tensor-train format}
\label{sec:notation}

We use lower case letters for vectors, capital letters for matrices, and calligraphic capital letters for tensors. The number of entries in one dimension of a tensor is referred to as the mode size. We use the MATLAB command ``reshape'' for the transformation between vectors, matrices, and tensors, which does not change the ordering of the entries. In particular, the unknown and the RHS of \cref{eq:sys,eq:sys_ten} are $x=\reshape(\cX,\prod_k n_k,1)$ and $f=\reshape(\cF,\prod_k n_k,1)$. With this ordering, the factor $A_k$ in \cref{eq:sys} acts on the $k$th index of $\cX$. In addition, we denote the $k$th unfolding of $\cX$ by
\[
X_k=\reshape\left(\cX,\ \prod_{s=1}^{k}n_s,\ \prod_{s=k+1}^{d}n_s\right),\qquad 1\le k\le d-1 .
\]
We write $\norm{\cdot}_2$ for the Euclidean norm of a vector and the spectral norm of a matrix, and $\norm{\cdot}_F$ for the Frobenius norm. For a symmetric positive definite matrix $L$, we denote its energy norm by $\norm{v}_L=\left(v\tr Lv\right)^{1/2}$, with the relation
\begin{equation}\label{eq:normequiv}
\norm{v}_L\le\norm{L}_2^{1/2}\norm{v}_2,\qquad \norm{v}_2\le\norm{L^{-1}}_2^{1/2}\norm{v}_L .
\end{equation}

The TT format of a tensor $\cX$ is
\[
\cX_{i_1,\dots,i_d}=\mathcal{G}_1(:,i_1,:)\,\mathcal{G}_2(:,i_2,:)\cdots\mathcal{G}_d(:,i_d,:),\qquad 1\le i_k\le n_k,
\]
where $\mathcal{G}_k\in\R^{r_{k-1}\times n_k\times r_k}$ for $1\le k\le d$ are called the TT cores, and $r_0=r_d=1$. The storage cost is $\sum_{k=1}^{d}r_{k-1}r_kn_k$, which is linear in both $d$ and $n_k$. The smallest possible values of $r_1,\dots,r_{d-1}$ are the TT ranks of $\cX$, and they equal the ranks of the unfoldings $X_1,\dots,X_{d-1}$~\cite{oseledets2011tensor}. Accordingly, for a tolerance $\varepsilon$, we refer to the numerical ranks of the unfoldings as the TT $\varepsilon$-ranks, and these are the ranks $r_k$ that we use in practice. For two cores $\mathcal{G}_1$ and $\mathcal{G}_2$, we write $\mathcal{G}_1\bowtie\mathcal{G}_2$ for their contraction over the shared rank index, and the matrix
\[
G_{\le k}=\reshape\big(\mathcal{G}_1\bowtie\cdots\bowtie\mathcal{G}_k,\ n_1\cdots n_k,\ r_k\big)
\]
is called the $k$th left interface, and the $k$th right interface $G_{>k}\in\R^{(n_{k+1}\cdots n_d)\times r_k}$ is defined in the same way from the last $d-k$ cores, so that $X_k=G_{\le k}G_{>k}\tr$. Throughout this paper, the RHS $\cF$ of \cref{eq:sys_ten} is given in the TT format with cores $\mathcal{U}_1,\dots,\mathcal{U}_d$, TT ranks $R_1,\dots,R_{d-1}$, and interfaces $U_{\le k}$ and $U_{>k}$.

\subsection{Sylvester equations for the unfoldings}
\label{sec:unfold}

We write $A_{\le k}=A_k\oplus\cdots\oplus A_1$ and $A_{>k}=A_d\oplus\cdots\oplus A_{k+1}$. Since $\cA=A_{>k}\oplus A_{\le k}$, the Sylvester tensor equation \cref{eq:sys,eq:sys_ten} is equivalent to the Sylvester matrix equation
\begin{equation}\label{eq:unfold}
A_{\le k}X_k+X_kA_{>k}\tr=U_{\le k}U_{>k}\tr,\qquad 1\le k\le d-1,
\end{equation}
whose RHS has rank at most $R_k$. We also assume that the spectrum of $-A_k$ is contained in an interval of the positive real axis,
\begin{equation}\label{eq:intervals}
\Lambda(-A_k)\subset\left[\lambda_k^{\min},\lambda_k^{\max}\right],\qquad 0<\lambda_k^{\min}\le\lambda_k^{\max},
\end{equation}
which holds for instance when $A_k$ is a discretized diffusion operator. Then the spectra of $A_{\le k}$ and $-A_{>k}$ are contained in the Minkowski sums
\begin{equation}\label{eq:EF}
E_k=-\sum_{j\le k}\left[\lambda_j^{\min},\lambda_j^{\max}\right],\qquad F_k=\sum_{j>k}\left[\lambda_j^{\min},\lambda_j^{\max}\right],
\end{equation}
which are two intervals on opposite sides of the origin, so \cref{eq:unfold} has a unique solution. We set $L=-\cA$, so that when all $A_k$ are symmetric, $L$ is SPD. For non-normal $A_k$, the intervals in \cref{eq:intervals} are replaced by compact convex sets that contain the fields of values, as described in section~\SMtheory.1 of the supplementary materials.

\subsection{Zolotarev numbers}
\label{sec:zolotarev}

The Zolotarev number of order $l$ for two disjoint compact sets $E,F\subset\C$ is
\begin{equation}\label{eq:zolo}
Z_l(E,F)=\min_{r\in\mathcal{R}_{l,l}}\frac{\sup_{z\in E}|r(z)|}{\inf_{z\in F}|r(z)|},
\end{equation}
where $\mathcal{R}_{l,l}$ is the set of rational functions with numerator and denominator of degree at most $l$~\cite{zolotarev1877application,gonchar1969zolotarev}. It follows from the definition that $Z_l$ is monotone with respect to set inclusion. For two real intervals $E=[a,b]$ and $F=[a',b']$, the minimizer is known explicitly in terms of elliptic functions, with zeros $p_1,\dots,p_l$ in $E$ and poles $q_1,\dots,q_l$ in $F$~\cite{lebedev1977zolotarev,wachspress2013adi}. Moreover~\cite{beckermann2017singular},
\begin{equation}\label{eq:zbound}
Z_l(E,F)\le4\rho^{-l},\qquad \rho=\exp\Big(\frac{\pi^2}{\log(16\crr)}\Big),\qquad \crr=\frac{|(a'-a)(b'-b)|}{|(a'-b)(b'-a)|},
\end{equation}
where $\crr$ is the cross-ratio of the four endpoints. The cross-ratio is invariant under M\"obius transformations, and it is the only quantity where the two intervals enter the bound. To reach $Z_l(E,F)\le\varepsilon$, it is therefore sufficient to take
\begin{equation}\label{eq:lcount}
l(\varepsilon)=\Big\lceil\frac{1}{\pi^2}\log\frac{4}{\varepsilon}\,\log(16\crr)\Big\rceil
\end{equation}
shifts. Bounds of the same type for sets in the complex plane are derived with Faber rational functions in~\cite{rubin2022bounding}.

\subsection{Factored ADI and rational Krylov subspaces}
\label{sec:fadi}

Consider the Sylvester equation $MX+XB\tr=UG\tr$, where $U$ has $R$ columns, and where the spectra of $M$ and $-B$ are contained in $E$ and $F$ respectively. Given scalars $p_1,\dots,p_l$ and $q_1,\dots,q_l$, the fADI method~\cite{benner2009adi} computes
\begin{equation}\label{eq:fadi}
\begin{aligned}
Z_1&=(M-q_1I)^{-1}U, & Z_j&=\big[I+(q_j-p_{j-1})(M-q_jI)^{-1}\big]Z_{j-1},\\
Y_1&=-(B+p_1I)^{-1}G, & Y_j&=\big[I-(p_j-q_{j-1})(B+p_jI)^{-1}\big]Y_{j-1},
\end{aligned}
\end{equation}
for $2\le j\le l$, and returns the approximation
\begin{equation}\label{eq:fadiiter}
X^{(l)}=\sum_{j=1}^{l}(q_j-p_j)Z_jY_j\tr ,
\end{equation}
whose rank is at most $Rl$ and whose error satisfies
\begin{equation}\label{eq:fadierr}
X-X^{(l)}=r_l(M)\,X\,r_l(-B\tr)^{-1},\qquad r_l(z)=\prod_{j=1}^{l}\frac{z-p_j}{z-q_j} .
\end{equation}
If $M$ and $B$ are normal, then $\norm{r_l(M)}_2\le\sup_E|r_l|$ and $\norm{r_l(-B)^{-1}}_2\le1/\inf_F|r_l|$. If, in addition, $p_1,\dots,p_l$ are the zeros and $q_1,\dots,q_l$ are the poles of the minimizer in \cref{eq:zolo}, then we can bound the error in the spectral and in the Frobenius norm by~\cite{beckermann2017singular,shi2021compressibility}
\begin{equation}\label{eq:fadibound}
\norm{X-X^{(l)}}_2\le Z_l(E,F)\norm{X}_2,\qquad \norm{X-X^{(l)}}_F\le Z_l(E,F)\norm{X}_F .
\end{equation}

Two properties of the fADI method are essential for this paper. First, if the poles $q_1,\dots,q_l$ are distinct and none of them coincides with a zero $p_j$, the columns of all left factors span the rational Krylov space~\cite{ruhe1984rational,li2002low,flagg2013adi}
\begin{equation}\label{eq:rks}
\range\big([Z_1,\dots,Z_l]\big)=\range\left(\left[(M-q_1I)^{-1}U,\ \dots,\ (M-q_lI)^{-1}U\right]\right),
\end{equation}
which depends on the poles $q_j$ only. The zeros $p_j$ enter the coefficients of the iterate, but not its column space. Similarly, the right factors span a rational Krylov space of $B$ that depends on the zeros only. Second, for every rational function $r\in\mathcal{R}_{j,j}$, the matrix $X-r(M)Xr\left(-B\tr\right)^{-1}$ has rank at most $Rj$. This rank identity is the key to the singular value bound~\cite[Theorem~2.1]{beckermann2017singular}
\begin{equation}\label{eq:bt}
\sigma_{Rj+1}(X)\le Z_j(E,F)\,\sigma_1(X)
\end{equation}
for normal $M$ and $B$. In combination with \cref{eq:lcount}, the numerical rank of $X$ at a tolerance $\varepsilon$ is at most $R\,l(\varepsilon)$.

The fADI iterate \cref{eq:fadiiter} requires the zeros and the poles. In contrast, the rational Krylov space \cref{eq:rks} requires the poles only, and it can be computed either by the recurrence \cref{eq:fadi} or from the $l$ independent shifted solves on the right of \cref{eq:rks}. On this space, one can compute the Galerkin approximation of $X$, as in the rational Krylov subspace methods~\cite{druskin2011adaptive,beckermann2011error}. The fADI iterate has its columns in the same space, but it is in general a different approximation, and the two coincide for a particular choice of the shifts~\cite{flagg2013adi}. For symmetric $M$ and $B$ with the Zolotarev shifts, the Galerkin approximation is at least as accurate as the fADI iterate in the energy norm~\cite{druskin2011analysis,beckermann2011error}. The two can differ substantially when the zeros are not well chosen, which is the case for the non-normal problems in \cref{sec:nonnormal}.

\section{The TT-fADI method}
\label{sec:algorithm}

In this section, we describe TT-fADI to directly solve \cref{eq:sys_ten}. The method follows the logic of the TT-SVD algorithm~\cite{oseledets2011tensor}, which computes the TT cores sequentially from ON bases of the column spaces of projected unfoldings. The difference is that the unfoldings of the solution are not available. Instead, every unfolding satisfies the Sylvester equation \cref{eq:unfold}, and the fADI method provides a basis of its column space without forming the solution. TT-fADI takes only this basis from the fADI method and does not form the fADI iterate \cref{eq:fadiiter}.

\subsection{One stage of the sweep}
\label{sec:stage}

The method first constructs $Q_1,\dots,Q_{d-2}$, where each $Q_k\in\R^{r_{k-1}n_k\times r_k}$ has ON columns and is reshaped into the TT core of size $r_{k-1}\times n_k\times r_k$ when needed. The left interface $Q_{\le k}\in\R^{(n_1\cdots n_k)\times r_k}$ of the first $k$ cores thus has ON columns, and we denote by $V_k=\range(Q_{\le k})$ the subspace it spans. In addition, we set $r_0=1$, $Q_{\le0}=1$, and $V_0=\R$. 

If the first $k-1$ cores are already computed and we restrict the column space of the unknown in \cref{eq:unfold} to $\R^{n_k}\otimes V_{k-1}$, we obtain the Sylvester equation
\begin{equation}\label{eq:stage}
M_k\widehat X_k+\widehat X_kB_k\tr=U_kU_{>k}\tr,\qquad M_k=I_{n_k}\otimes\widehat A_{k-1}+A_k\otimes I_{r_{k-1}},\qquad B_k=A_{>k},
\end{equation}
for an unknown $\widehat X_k\in\R^{r_{k-1}n_k\times(n_{k+1}\cdots n_d)}$, where
\begin{equation}\label{eq:restricted}
\widehat A_{k-1}=Q_{\le k-1}\tr A_{\le k-1}Q_{\le k-1}\in\R^{r_{k-1}\times r_{k-1}},\quad U_k=(I_{n_k}\otimes Q_{\le k-1}\tr)U_{\le k}\in\R^{r_{k-1}n_k\times R_k}.
\end{equation}
We refer to solving for each $Q_k$ as one stage and \cref{eq:stage} as the stage equation. Its left coefficient matrix is the Kronecker sum of a small dense matrix $\widehat A_{k-1}$ and an original matrix $A_k$, and its RHS has rank at most $R_k$. Both quantities in \cref{eq:restricted} are updated recursively, without any operation on vectors of length $n_1\cdots n_{k-1}$:
\begin{equation}\label{eq:recursions}
\widehat A_k=Q_k\tr M_kQ_k,\qquad U_{k+1}=\big(I_{n_{k+1}}\otimes(Q_k\tr U_k)\big)\reshape(\mathcal{U}_{k+1},R_kn_{k+1},R_{k+1}).
\end{equation}

Let $p_j^{(k)}\in E_k$ and $q_j^{(k)}\in F_k$ for $1\le j\le l_k$ be the zeros and poles of the minimizer in \cref{eq:zolo} for the intervals \cref{eq:EF}, where $l_k$ is given by \cref{eq:lcount} with a shift tolerance $\eshift$. Since only the column space of $\widehat X_k$ is needed for the $k$th core, we use the first property~\cref{eq:rks} of \cref{sec:fadi} and form the rational Krylov basis
\begin{equation}\label{eq:W}
W_k=\left[\left(M_k-q_1^{(k)}I\right)^{-1}U_k,\ \dots,\ \left(M_k-q_{l_k}^{(k)}I\right)^{-1}U_k\right]\in\R^{r_{k-1}n_k\times R_kl_k}.
\end{equation}
The recurrence \cref{eq:fadi}, which is used in~\cite{shi2021compressibility}, computes a basis of the same space with the same number of shifted solves, but every step requires the result of the previous one. In contrast, the blocks of \cref{eq:W} are independent of each other and can be computed in parallel, as in the parallel rational Arnoldi algorithm~\cite{berljafa2017parallelization}.

The matrix $M_k-qI$ in \cref{eq:W} has size $r_{k-1}n_k$, but we do not form and solve it explicitly. Instead, let $\widehat A_{k-1}=\Phi T\Phi\tr$ be a real Schur form with an orthogonal matrix $\Phi$ and a quasi-triangular matrix $T$. Then
\[
(M_k-qI)w=u\quad\Longleftrightarrow\quad\big(I_{n_k}\otimes T+A_k\otimes I_{r_{k-1}}-qI\big)(I_{n_k}\otimes\Phi\tr)w=(I_{n_k}\otimes\Phi\tr)u,
\]
and a block back substitution over $T$ reduces the system to one linear system with the coefficient matrix $A_k+(t_{aa}-q)I$ for every real eigenvalue $t_{aa}$ of $\widehat A_{k-1}$, and to one linear system of size $2n_k$ for every complex conjugate pair. This procedure is exact up to rounding errors, and it only requires a solver for shifted copies of $A_k$. Alternatively, the shifted system is itself a Sylvester equation with the coefficient matrices $\widehat A_{k-1}$ and $A_k-qI$, and it can be solved approximately by an inner ADI iteration, as in~\cite{shi2021compressibility}. This requires fewer solves with $A_k$, at the price of an additional approximation error.

The columns of $W_k$ are typically far from orthogonal, which is a known difficulty of rational Krylov bases that are computed from simultaneous solves~\cite{berljafa2017parallelization}, and their number exceeds the numerical rank of $\widehat X_k$. Therefore, we compute a column-pivoted QR factorization (CPQR)~\cite{businger1965linear,gu1996efficient} of $W_k$, and keep the columns with pivots
\begin{equation}\label{eq:cpqr}
|R_{jj}|>\tol\cdot|R_{11}|,
\end{equation}
where $\tol$ is the truncation tolerance. The retained ON columns form the core $Q_k$, and their number is the rank $r_k$. The right factors of the fADI iterate \cref{eq:fadiiter} are not needed, since the next stage starts again from the projected RHS $U_{k+1}$. In particular, the zeros $p_j^{(k)}$ are not used at this stage.

In total, stage $k$ requires at most $r_{k-1}l_k$ factorizations of shifted copies of $A_k$, each followed by solves for $R_k$ RHSs, and one column-pivoted QR factorization of a matrix of size $r_{k-1}n_k\times R_kl_k$. In \cref{sec:shiftsranks}, we show that $l_k$ and $r_k$ are bounded independently of $d$, so the cost of the sweep is linear in $d$.

\subsection{The last two cores}
\label{sec:lastpair}

At stage $d-1$, the stage equation \cref{eq:stage} has $B_{d-1}=A_d$, and both of its factors are required for the last two TT cores. We compute the left basis $Q_Z$ from \cref{eq:W} with the poles $q_j^{(d-1)}$, and the right basis $Q_Y$ in the same way from the blocks $(A_d+p_j^{(d-1)}I)^{-1}U_{>d-1}$. Following the rational Krylov subspace method for Sylvester equations~\cite{druskin2011adaptive,beckermann2011error}, we then solve the projected equation
\begin{equation}\label{eq:lastgalerkin}
\left(Q_Z\tr M_{d-1}Q_Z\right)S+S\left(Q_Y\tr A_dQ_Y\right)\tr=\left(Q_Z\tr U_{d-1}\right)\left(Q_Y\tr U_{>d-1}\right)\tr
\end{equation}
with the Bartels--Stewart algorithm~\cite{bartels1972solution}, and we truncate the singular value decomposition $S=U_S\Sigma V_S\tr$ at $\sigma_j\le\tol\,\sigma_1$. The last two cores are $Q_ZU_S\Sigma$ and $(Q_YV_S)\tr$. Without the truncation \cref{eq:cpqr}, the fADI iterate \cref{eq:fadiiter} of the last stage equation belongs to $\range(Q_Y)\otimes\range(Q_Z)$, and the solution of \cref{eq:lastgalerkin} is the Galerkin approximation on the same space. We summarize the complete procedure in \cref{alg:ttfadi}.

\begin{algorithm}[htb]
\caption{TT-fADI: Given a Sylvester tensor equation \cref{eq:sys} with a RHS in the TT format, compute the solution in the TT format.}
\label{alg:ttfadi}
\begin{algorithmic}[1]
\Require Matrices $A_1,\dots,A_d$ with spectral intervals \cref{eq:intervals}, TT cores $\mathcal{U}_1,\dots,\mathcal{U}_d$ of the RHS, truncation tolerance $\tol$, and shift tolerance $\eshift$.
\Ensure TT cores $\mathcal{T}_1,\dots,\mathcal{T}_d$ of an approximate solution $\cX_\TT$.
\State Set $r_0=1$, $\widehat A_0=0$, and $U_1=\reshape(\mathcal{U}_1,n_1,R_1)$.
\For{$1\le k\le d-2$}
  \State Compute the shifts $p_j^{(k)},q_j^{(k)}$ with $1\le j\le l_k$ for intervals $E_k$ and $F_k$ in \cref{eq:EF}.
  \State Compute a real Schur form of $\widehat A_{k-1}$.
  \For{$1\le j\le l_k$} \Comment{independent, in parallel}
    \State Solve $(M_k-q_j^{(k)}I)W_k^{(j)}=U_k$ as described in \cref{sec:stage}.
  \EndFor
  \State Set $W_k=\left[W_k^{(1)},\cdots,W_k^{(l_k)}\right]$.
  \State Find $Q_k$ with $r_k$ ON columns from $W_k$ using CPQR and the rule \cref{eq:cpqr}.
  \State Set $\mathcal{T}_k=\reshape(Q_k,r_{k-1},n_k,r_k)$.
  \State Update $\widehat A_k$ and $U_{k+1}$ with \cref{eq:recursions}.
\EndFor
\State Compute $Q_Z$ and $Q_Y$ for the stage equation with $k=d-1$ as in \cref{sec:lastpair}.
\State Solve \cref{eq:lastgalerkin} for $S$, and compute its truncated singular value decomposition $U_S\Sigma V_S\tr$.
\State Set $\mathcal{T}_{d-1}=\reshape(Q_ZU_S\Sigma,r_{d-2},n_{d-1},r_{d-1})$ and $\mathcal{T}_d=(Q_YV_S)\tr$.
\end{algorithmic}
\end{algorithm}

\subsection{Variants and extensions}
\label{sec:variants}

We consider the following variants and extensions of~\cref{alg:ttfadi}.
\begin{itemize}[leftmargin=*]
\item \textbf{Complex shifts.} For non-normal $A_k$, the intervals \cref{eq:intervals} are replaced by sets in the complex plane, and the shifts appear in complex conjugate pairs. The corresponding pairs of shifted solves are combined so that the basis $W_k$ remains real~\cite{benner2013efficient}. We describe the choice of the shifts, including the set of candidate points from which they are selected, in section~\SMtheory.3 of the supplementary materials.
\item \textbf{Final rounding.} Every stage keeps a basis of the rational Krylov space instead of the stage solution, so the TT ranks of the output can exceed the TT $\varepsilon$-ranks of the solution. We therefore apply a TT rounding~\cite{oseledets2011tensor} with tolerance $\tol$ to the output.
\end{itemize}

\subsection{Parallel implementation}
\label{sec:parallel}

We implement TT-fADI in C with MPI for the special case that the coefficient matrices $A_1,\dots,A_d$ are sparse. We distribute the cores of the solution and the RHS by blocks of rows with respect to the physical index of size $n_k$. By the reduction in \cref{sec:stage}, stage $k$ requires $r_{k-1}l_k$ linear systems with coefficient matrices $A_k+(t-q)I$, one for each eigenvalue $t$ of $\widehat A_{k-1}$ and each shift $q$, and these systems are independent of each other. We split all processes into groups, and divide the systems evenly among groups. Every group carries out its sparse factorizations and solves with SuperLU\_DIST~\cite{li2003superlu} on its own communicator, and the results are redistributed to the block row layout. Since the sparsity pattern of $A_k+\sigma I$ does not depend on $\sigma$, the ordering and the symbolic factorization are computed once for each group and each sparsity pattern, and they are reused for all shifts and all stages. The CPQR of $W_k$ is computed with a tall-skinny QR tree across the processes, with pivoting at the root of the tree~\cite{demmel2012communication}. Furthermore, the projections in \cref{eq:recursions} only need local products and one reduction, as in the parallel TT arithmetic of~\cite{daas2022parallel}. In this way, no quantity of size $n_k$ is gathered on a single process, and the only serial parts of the algorithm are the ordering and the symbolic factorization inside SuperLU\_DIST and the small dense computations, namely the Schur forms of $\widehat A_{k-1}$, the pivoted QR factorization at the root of the tree, and \cref{eq:lastgalerkin}.

\section{Error and rank analysis}
\label{sec:analysis}

In this section, we analyze \cref{alg:ttfadi}. The analysis starts by showing that the sweep is a sequence of Galerkin projections onto nested subspaces in \cref{sec:galerkin}. For SPD operators, this property turns the error of the sweep into a sum of the errors of the individual stages, and we bound it in \cref{sec:energy}. \Cref{sec:shiftsranks} answers the question of what this costs, and shows that the number of shifts and the TT ranks are independent of $d$. \Cref{sec:nonnormal} states the error bound for non-normal operators, where two steps of the SPD argument are no longer available. The detailed analysis for non-normal operators and the choice of their shifts are contained in section~\SMtheory{} of the supplementary materials. The analysis in this section combines quantities from \cref{sec:preliminaries,sec:algorithm}, and we collect them in \cref{tab:notation} for reference.

\begin{table}[htb]
\centering\footnotesize
\caption{Notation used in the analysis.}
\label{tab:notation}
\begin{tabular}{@{}lp{0.8\textwidth}@{}}
\toprule
symbol & meaning\\
\midrule
$x$, $x_\TT$ & solution of \cref{eq:sys} and output of \cref{alg:ttfadi}, both as vectors\\
$\cA$, $A_k$ & operator $A_d\oplus\cdots\oplus A_1$ in \cref{eq:sys} with coefficient matrices $A_k$\\
$A_{\le k}$, $A_{>k}$ & partial Kronecker sums $A_k\oplus\cdots\oplus A_1$ and $A_d\oplus\cdots\oplus A_{k+1}$ in \cref{eq:unfold}\\
$L$, $\norm{\cdot}_L$, $\kappa(L)$ & $L=-\cA$, its energy norm when it is SPD, and its condition number $\norm{L}_2\norm{L^{-1}}_2$\\
$R_k$, $r_k$ & TT ranks of the RHS and of the computed solution\\
$E_k$, $F_k$ & sets in \cref{eq:EF} that contain the spectra of $A_{\le k}$ and $-A_{>k}$\\
$Z_l(E,F)$ & Zolotarev number \cref{eq:zolo} of order $l$ for the sets $E$ and $F$\\
$l_k$, $\eshift$ & number of shifts at stage $k$ and shift tolerance in \cref{eq:lcount}\\
$Q_k$, $Q_{\le k}$, $V_k$ & $k$th core, left interface of the first $k$ cores, and its range, as in \cref{sec:stage}\\
$M_k$, $B_k$, $\widehat X_k$ & coefficient matrices and solution of the stage equation \cref{eq:stage}\\
$\widehat X_k^{(l)}$ & fADI iterate \cref{eq:fadiiter} of the stage equation after $l$ steps, used in the analysis only\\
$W_k$ & rational Krylov basis \cref{eq:W} at stage $k$\\
$\tol$ & truncation tolerance in \cref{eq:cpqr}\\
$Q_Z$, $Q_Y$ & left and right bases at the last stage, as in \cref{sec:lastpair}\\
\bottomrule
\end{tabular}
\end{table}

\subsection{The sweep as a sequence of Galerkin projections}
\label{sec:galerkin}

For a subspace $\cV$ with an ON basis $Q$, the Galerkin approximation of the solution of $Lx=b$ on $\cV$ is $x_G=Qy$, where $y$ solves $(Q\tr LQ)y=Q\tr b$~\cite[Chapter~5]{saad2003iterative}.

We start by defining the subspaces $\cV_k=\R^{n_{k+1}\cdots n_d}\otimes V_k$ for $0\le k\le d-2$ and $\cV_{d-1}=\range(Q_Y)\otimes\range\big((I_{n_{d-1}}\otimes Q_{\le d-2})Q_Z\big)$, where $V_k$ is the range of $Q_{\le k}$ listed in~\cref{sec:stage}. In addition, we denote by $x^{(k)}$ the Galerkin approximation of the solution of \cref{eq:sys} on $\cV_k$. In particular, $\cV_0$ is the whole space and $x^{(0)}=x$.

\begin{proposition}\label{prop:galerkin}
The following statements hold for \cref{alg:ttfadi}.
\begin{enumerate}[label=(\roman*)]
\item The stage equation \cref{eq:stage} is the Galerkin equation that defines $x^{(k-1)}$. Its solution $\widehat X_k$ is the $k$th unfolding of $x^{(k-1)}$ expressed in the basis $Q_{\le k-1}$.
\item The subspaces are nested, $\cV_{d-1}\subset\cV_{d-2}\subset\cdots\subset\cV_0$. Without truncation of the singular values in \cref{sec:lastpair}, the output $x_\TT$ of the algorithm is $x^{(d-1)}$.
\item If $L=-\cA$ is SPD, then $x^{(k)}$ is the $L$-orthogonal projection of $x^{(j)}$ onto $\cV_k$ for every $j\le k$.
\end{enumerate}
\end{proposition}

\begin{proof}
For (i), let $P=I_{n_k\cdots n_d}\otimes Q_{\le k-1}$, which is an ON basis of $\cV_{k-1}$. The Galerkin equation on $\cV_{k-1}$ is $P\tr\cA Py=P\tr f$. Since $\cA=A_{>k}\oplus A_k\oplus A_{\le k-1}$ and $Q_{\le k-1}$ has ON columns, we have $P\tr\cA P=A_{>k}\oplus A_k\oplus\widehat A_{k-1}$. If we reshape $y$ into a matrix whose rows correspond to the indices of $\widehat A_{k-1}$ and $A_k$, the left-hand-side becomes $M_k\widehat X_k+\widehat X_kB_k\tr$, and the RHS becomes $(I_{n_k}\otimes Q_{\le k-1}\tr)U_{\le k}U_{>k}\tr=U_kU_{>k}\tr$. For (ii), $V_k\subset\R^{n_k}\otimes V_{k-1}$ holds by the construction of $Q_{\le k}$ from $Q_{\le k-1}$ and $Q_k$, and \cref{eq:lastgalerkin} is the Galerkin equation on $\cV_{d-1}\subset\cV_{d-2}$. For (iii), the Galerkin condition $Q\tr L(x-x_G)=0$ states that $x-x_G$ is orthogonal to $\cV$ in the inner product induced by $L$, so $x_G$ is the $L$-orthogonal projection of $x$ onto $\cV$, and orthogonal projections onto nested subspaces compose.
\end{proof}

\Cref{prop:galerkin} shows that the matrix $\widehat X_k$ is not a perturbation of the projected exact unfolding $(I\otimes Q_{\le k-1}\tr)X_k$, whose analysis requires a bound of the inverse of the Kronecker sum. It is the exact unfolding of a Galerkin approximation. Hence, in exact arithmetic, the only approximations made by the sweep are the finite number of shifts and the rank truncation, and the propagation of errors from one stage to the next is governed by the properties of Galerkin projections, which we quantify next. The fADI iterate of the stage equation is never formed by \cref{alg:ttfadi}. In the following, it only serves as a comparison element in the proofs, since it belongs to $\cV_k$ and its error is known explicitly.

\subsection{Error bounds for SPD operators}
\label{sec:energy}
\label{sec:truncation} 

We first consider the case where all $-A_k$ are SPD, so that $L=-\cA$ is SPD and induces the energy norm $\norm{\cdot}_L$. By \cref{prop:galerkin}, the Galerkin approximations $x^{(k)}$ are then $L$-orthogonal projections of the solution onto nested subspaces. Hence, the error of the sweep splits into the contributions of the individual stages, and each contribution is the distance of $x^{(k-1)}$ to the next subspace, which we bound with the fADI iterate of the stage equation. We start with the case in which the error only comes from the shifts.
\begin{theorem}\label{thm:energy}
Let $-A_k$ be SPD for $1\le k\le d$, and let $l_k$ be the number of shifts at stage $k$ for the intervals $E_k$ and $F_k$ in \cref{eq:EF}. Suppose there is no truncation in~\cref{alg:ttfadi}, so that $Q_k$ spans the full rational Krylov space \cref{eq:W} and the output $x_\TT$ equals the last Galerkin approximation $x^{(d-1)}$. Then
\begin{equation}\label{eq:energy}
\norm{x-x_\TT}_L^2\ \le\ \sum_{k=1}^{d-1}Z_{l_k}(E_k,F_k)^2\,\norm{x^{(k-1)}}_L^2\ \le\ \left(\sum_{k=1}^{d-1}Z_{l_k}(E_k,F_k)^2\right)\norm{x}_L^2,
\end{equation}
where $Z_{l_k}(E_k,F_k)$ is the Zolotarev number \cref{eq:zolo} and $x^{(k-1)}$ is the Galerkin approximation on $\cV_{k-1}$.
\end{theorem}

\begin{proof}
By \cref{prop:galerkin}(iii), $x-x^{(k-1)}$ is $L$-orthogonal to $\cV_{k-1}$, and $x^{(k-1)}-x^{(k)}$ belongs to $\cV_{k-1}$. The Pythagorean identity therefore gives
\begin{equation}\label{eq:pyth}
\norm{x-x^{(k)}}_L^2=\norm{x-x^{(k-1)}}_L^2+\norm{x^{(k-1)}-x^{(k)}}_L^2 .
\end{equation}
Since $x^{(k)}$ is the best approximation of $x^{(k-1)}$ in $\cV_k$ with respect to the energy norm, we have $\norm{x^{(k-1)}-x^{(k)}}_L\le\norm{x^{(k-1)}-v}_L$ for every $v\in\cV_k$. We choose $v$ as the fADI iterate $\widehat X_k^{(l_k)}$ of the stage equation \cref{eq:stage}, expressed in the full space through the basis $Q_{\le k-1}$. Without truncation, its column space is contained in $\range(Q_k)$ by \cref{eq:rks}, so $v\in\cV_k$ for $k\le d-2$. For $k=d-1$, both factors of the iterate are contained in the two-sided space, so $v\in\cV_{d-1}$ as well. In the coordinates of the basis $Q_{\le k-1}$, the error formula \cref{eq:fadierr} reads $x^{(k-1)}-v=\mathcal{E}x^{(k-1)}$ with $\mathcal{E}=r_{l_k}(-B_k)^{-1}\otimes r_{l_k}(M_k)$. The operator $\mathcal{E}$ is a function of $I\otimes M_k$ and $B_k\otimes I$, so it commutes with the restricted operator $\widehat L_k=-(B_k\oplus M_k)$ and with its square root. Hence, for every vector $w$,
\[
\norm{\mathcal{E}w}_{\widehat L_k}=\big\|\mathcal{E}\,\widehat L_k^{1/2}w\big\|_2\le\norm{\mathcal{E}}_2\norm{w}_{\widehat L_k} \le Z_{l_k}(E_k,F_k)\norm{w}_{\widehat L_k},
\]
where the last inequality holds because $M_k$ and $B_k$ are symmetric, and the spectra of $M_k$ and $-B_k$ are contained in $E_k$ and $F_k$. The energy norm of an element of $\cV_{k-1}$ equals the $\widehat L_k$-norm of its coordinate vector, since $Q_{\le k-1}$ has ON columns. This shows $\norm{x^{(k-1)}-x^{(k)}}_L\le Z_{l_k}(E_k,F_k)\norm{x^{(k-1)}}_L$. Summing \cref{eq:pyth} over $k$ proves the first inequality in \cref{eq:energy}, and the second one follows from $\norm{x^{(k-1)}}_L\le\norm{x}_L$, since orthogonal projections do not increase the norm.
\end{proof}

\begin{corollary}\label{cor:d}
Under the assumptions of \cref{thm:energy}, if the shifts are chosen such that $Z_{l_k}(E_k,F_k)\le\eshift$ for every stage, then
\[
\norm{x-x_\TT}_L\le\sqrt{d-1}\ \eshift\norm{x}_L,\qquad \norm{x-x_\TT}_2\le\kappa(L)^{1/2}\sqrt{d-1}\ \eshift\norm{x}_2 .
\]
\end{corollary}

\begin{proof}
The first bound is \cref{eq:energy}, and the second one follows from \cref{eq:normequiv}.
\end{proof}

The energy norm bound contains no condition number, and the errors of the stages add in squares instead of being amplified from one stage to the next. Both properties are consequences of \cref{prop:galerkin} and of the commutation argument in the proof. We do not have a $2$-norm bound that is free of the condition number, as an $L$-orthogonal projection is quasi-optimal in the $2$-norm only up to the factor $\kappa(L)^{1/2}$ in the worst case. However, this factor $\kappa(L)^{1/2}$ is not observed in our experiments.

\Cref{thm:energy} isolates the error of the shifts by assuming that $Q_k$ spans all columns of $W_k$. We now remove this assumption and include the rank truncation. With the rule \cref{eq:cpqr} and the truncation tolerance $\tol$, the pivoted QR factorization guarantees $\norm{(I-Q_kQ_k\tr)W_k}_2\le c_{\mathrm{qr}}\,\tol\,\norm{W_k}_2$ where $W_k$ denotes the rational Krylov basis \cref{eq:W}, with a constant $c_{\mathrm{qr}}$ that depends on the pivoting strategy~\cite{gu1996efficient} and on the number of columns of $W_k$. For the column pivoting of~\cite{businger1965linear}, every column of the discarded block of the triangular factor has a norm of at most $\tol\,|R_{11}|\le\tol\,\norm{W_k}_2$, so that $c_{\mathrm{qr}}\le(R_kl_k)^{1/2}$. For any matrix $C_k$ with $\widehat X_k^{(l_k)}=W_kC_k$ for the fADI iterate, we have
\begin{equation}\label{eq:truncloss}
\norm{(I-Q_kQ_k\tr)\widehat X_k^{(l_k)}}_F\le c_{\mathrm{qr}}\,\tol\,\norm{W_k}_2\norm{C_k}_F ,
\end{equation}
so the truncation is accurate relative to $\norm{W_k}_2\norm{C_k}_F$, which is an upper bound for $\norm{\widehat X_k^{(l_k)}}_F=\norm{W_kC_k}_F$. Since this bound need not be sharp, we state the next result under an assumption on the ratio of the two quantities.

\begin{theorem}\label{thm:trunc}
Let $-A_k$ be SPD for $1\le k\le d$. Assume that there are matrices $C_k$ with $\widehat X_k^{(l_k)}=W_kC_k$ and a constant $C_0\ge1$ such that
\begin{equation}\label{eq:C0}
\norm{W_k}_2\norm{C_k}_F\le C_0\,\norm{\widehat X_k^{(l_k)}}_F,\qquad 1\le k\le d-1 ,
\end{equation}
and that the same condition holds for the right basis of the last stage, that is, for the matrix of the blocks $(A_d+p_j^{(d-1)}I)^{-1}U_{>d-1}$ in \cref{sec:lastpair} and the transpose of $\widehat X_{d-1}^{(l_{d-1})}$. Then the output $x_\TT$ of \cref{alg:ttfadi} with the truncation \cref{eq:cpqr} at tolerance $\tol$ and without the truncation of the singular values at the last stage satisfies
\begin{equation}\label{eq:trunc}
\frac{\norm{x-x_\TT}_L}{\norm{x}_L}\ \le\ \sqrt{d-1}\,\left(\max_{k}Z_{l_k}(E_k,F_k)+4\,\kappa(L)^{1/2}c_{\mathrm{qr}}C_0\,\tol\right),
\end{equation}
where $c_{\mathrm{qr}}$ is the constant in \cref{eq:truncloss}.
\end{theorem}

\begin{proof}
We proceed as in the proof of \cref{thm:energy}, where \cref{eq:pyth} and the best approximation property of $x^{(k)}$ remain valid with truncation. Let $v_0$ denote the fADI iterate $\widehat X_k^{(l_k)}$ expressed in the full space, and let $v\in\cV_k$ be the element that corresponds to $Q_kQ_k\tr\widehat X_k^{(l_k)}$. The commutation argument in the proof of \cref{thm:energy} bounds $\norm{x^{(k-1)}-v_0}_L$, and \cref{eq:normequiv}, \cref{eq:truncloss}, and \cref{eq:C0} bound $\norm{v_0-v}_L$, so that
\[
\norm{x^{(k-1)}-v}_L\le Z_{l_k}(E_k,F_k)\norm{x^{(k-1)}}_L+\norm{L}_2^{1/2}c_{\mathrm{qr}}C_0\,\tol\,\norm{\widehat X_k^{(l_k)}}_F .
\]
Since $M_k$ and $B_k$ are symmetric, and the spectra of $M_k$ and $-B_k$ are contained in $E_k$ and $F_k$, the bound \cref{eq:fadibound} applies to the stage equation and gives $\norm{\widehat X_k-\widehat X_k^{(l_k)}}_F\le Z_{l_k}(E_k,F_k)\norm{\widehat X_k}_F$. Together with the triangle inequality and $Z_{l_k}(E_k,F_k)\le1$, we get
\[
\norm{\widehat X_k^{(l_k)}}_F\le\norm{\widehat X_k}_F+\norm{\widehat X_k-\widehat X_k^{(l_k)}}_F\le2\norm{\widehat X_k}_F = 2\norm{x^{(k-1)}}_2,
\]
where the last equality holds as $\widehat X_k$ contains the coordinates of $x^{(k-1)}$ in the ON basis $Q_{\le k-1}$. Here we bound $Z_{l_k}(E_k,F_k)$ by $1$ instead of keeping it, since it only enters the truncation term through the factor $1+Z_{l_k}(E_k,F_k)$, and the product of $Z_{l_k}(E_k,F_k)$ and $\tol$ is of second order. By \cref{eq:normequiv}, and since the $L$-orthogonal projection $x^{(k-1)}$ of $x$ satisfies $\norm{x^{(k-1)}}_L\le\norm{x}_L$, we obtain
\[
\norm{x^{(k-1)}}_2\le\norm{L^{-1}}_2^{1/2}\norm{x^{(k-1)}}_L\le\norm{L^{-1}}_2^{1/2}\norm{x}_L .
\]
Since $x^{(k)}$ is the best approximation of $x^{(k-1)}$ in $\cV_k$, we insert bounds of $\norm{x^{(k-1)}}_L$ and $\norm{\widehat X_k^{(l_k)}}_F$ into that of $\norm{x^{(k-1)}-v}_L$ and use $\kappa(L)=\norm{L}_2\norm{L^{-1}}_2$ to get
\[
\norm{x^{(k-1)}-x^{(k)}}_L\le\norm{x^{(k-1)}-v}_L\le\Big(Z_{l_k}(E_k,F_k)+2\,\kappa(L)^{1/2}c_{\mathrm{qr}}C_0\,\tol\Big)\norm{x}_L
\]
for every stage $k\le d-2$. At the last stage, the right basis is truncated as well, and $v$ corresponds to $Q_ZQ_Z\tr\widehat XQ_YQ_Y\tr$ with $\widehat X=\widehat X_{d-1}^{(l_{d-1})}$. Since
\[
\norm{\widehat X-Q_ZQ_Z\tr\widehat XQ_YQ_Y\tr}_F\le\norm{\left(I-Q_ZQ_Z\tr\right)\widehat X}_F+\norm{\widehat X\left(I-Q_YQ_Y\tr\right)}_F ,
\]
the truncation term appears twice at this stage, which gives the factor $4$ in place of $2$. The claim follows by summing \cref{eq:pyth} over the $d-1$ stages.
\end{proof}

The truncation of the singular values of $S$ in \cref{sec:lastpair} is not covered by \cref{thm:trunc}. It adds at most $\norm{L}_2^{1/2}\norm{S-S_\tol}_F$ to the energy norm error, where $S_\tol$ denotes the truncated matrix. The constant $C_0$ is only computable on smaller problems. For SPD problems, it is between $3$ and $8$, as we report in section~\SMspd.2{} of the supplementary materials.

\subsection{Number of shifts and TT ranks}
\label{sec:shiftsranks}

We now determine what it costs to achieve $Z_{l_k}(E_k,F_k)\le\eshift$ at every stage. By \cref{sec:stage}, the work of stage $k$ is determined by the number of shifts $l_k$ that are needed to satisfy this condition and by the TT rank $r_{k-1}$ of the cores already computed, so these are the two quantities to bound. Both depend on the problem only through the cross-ratio of the intervals $E_k$ and $F_k$ in \cref{eq:EF}, which enters the number of shifts through \cref{eq:lcount} and the ranks through the singular value bound \cref{eq:bt}. We first show that this cross-ratio is bounded independently of $d$ and of the position of the stage.

\begin{lemma}\label{lem:cr}
Let $\lambda_j^{\min}$ and $\lambda_j^{\max}$ be the bounds of the spectral intervals in \cref{eq:intervals}, and let $\kappa_1=\max_{1\le j\le d}\lambda_j^{\max}/\lambda_j^{\min}$, $\mu_k=\sum_{j\le k}\lambda_j^{\min}$, and $t_k=\mu_k/\mu_d$. Then,
\[
E_k\subset[-\kappa_1\mu_k,\,-\mu_k],\quad F_k\subset\left[\mu_d-\mu_k,\ \kappa_1(\mu_d-\mu_k)\right], \quad 1\le k\le d-1,
\]
the cross-ratio of these two enclosing intervals is
\begin{equation}\label{eq:crt}
\crr(t_k)=t_k^2+(1-t_k)^2+t_k(1-t_k)\Big(\kappa_1+\frac{1}{\kappa_1}\Big)\ \le\ \frac{(1+\kappa_1)^2}{4\kappa_1},
\end{equation}
with equality at $t_k=1/2$. Moreover, the cross-ratio of $E_k$ and $F_k$ is at most $\crr(t_k)$, and for all $l \ge 1$,
\begin{equation}\label{eq:zuniform}
Z_l(E_k,F_k)\le Z_l\left([-\kappa_1,-1],[1,\kappa_1]\right).
\end{equation}
\end{lemma}

\begin{proof}
The inclusions follow from $\lambda_j^{\max}\le\kappa_1\lambda_j^{\min}$. With $a=-\kappa_1\mu_k$, $b=-\mu_k$, $a'=\mu_d-\mu_k$, and $b'=\kappa_1(\mu_d-\mu_k)$, the definition in \cref{eq:zbound} gives
\[
\crr=\frac{\big(\mu_d-\mu_k+\kappa_1\mu_k\big)\big(\kappa_1(\mu_d-\mu_k)+\mu_k\big)}{\kappa_1\mu_d^2}=\frac{\big(1-t_k+\kappa_1t_k\big)\big(\kappa_1(1-t_k)+t_k\big)}{\kappa_1},
\]
which expands to the equality in~\cref{eq:crt}. Since $t_k^2+(1-t_k)^2=1-2t_k(1-t_k)$, we further have
\[
\crr(t_k)=1+t_k(1-t_k)\,\frac{(\kappa_1-1)^2}{\kappa_1},
\]
and $t_k(1-t_k)\le1/4$ with equality at $t_k=1/2$. This gives the bound $1+(\kappa_1-1)^2/(4\kappa_1)=(1+\kappa_1)^2/(4\kappa_1)$, which is the cross-ratio of $[-\kappa_1,-1]$ and $[1,\kappa_1]$. Finally, the Zolotarev number of two real intervals is an increasing function of their cross-ratio, and it is monotone with respect to set inclusion. Hence, the cross-ratio of $E_k$ and $F_k$ is at most that of the enclosing intervals, and \cref{eq:zuniform} follows.
\end{proof}

We now turn to the number of shifts and the TT ranks. Since every unfolding of the solution satisfies the Sylvester equation \cref{eq:unfold} with a RHS of rank $R_k$, the singular value bound \cref{eq:bt} applies. The next theorem shows that the same holds for the stage solutions $\widehat X_k$, which determine the ranks of the computed cores.

\begin{theorem}\label{thm:rank}
Let $-A_k$ be SPD for $1\le k\le d$, $R_k$ be the TT ranks of the RHS, and $\kappa_1$ be defined as in \cref{lem:cr}. For $0<\varepsilon<1$, define
\begin{equation}\label{eq:lbar}
\bar l(\varepsilon)=\Big\lceil\frac{1}{\pi^2}\log\frac{4}{\varepsilon}\,\log\frac{4(1+\kappa_1)^2}{\kappa_1}\Big\rceil .
\end{equation}
Then the following statements hold for $1\le k\le d-1$.
\begin{enumerate}[label=(\roman*)]
\item The number of shifts $l_k$ at stage $k$, given by \cref{eq:lcount} with the shift tolerance $\eshift$, satisfies $l_k\le\bar l(\eshift)$.
\item The TT $\varepsilon$-ranks of the solution $\cX$ of \cref{eq:sys_ten} satisfy $r_k(\varepsilon)\le R_k\,\bar l(\varepsilon)$~\cite{shi2021compressibility}.
\item The stage solution $\widehat X_k$ in \cref{eq:stage}, which is the $k$th unfolding of the Galerkin approximation $x^{(k-1)}$, has numerical rank at most $R_k\,\bar l(\varepsilon)$ at the tolerance $\varepsilon$, and the TT ranks of the output of \cref{alg:ttfadi} satisfy $r_k\le R_kl_k\le R_k\,\bar l(\eshift)$.
\end{enumerate}
\end{theorem}

\begin{proof}
By \cref{lem:cr}, the cross-ratio of $E_k$ and $F_k$ is at most $(1+\kappa_1)^2/(4\kappa_1)$, so the number of shifts in \cref{eq:lcount} is at most $\bar l(\varepsilon)$ for every tolerance $\varepsilon$, which proves (i). For (ii), we apply \cref{eq:bt} to \cref{eq:unfold}, whose RHS has rank at most $R_k$. With \cref{eq:zbound}, this gives $\sigma_{R_kj+1}(X_k)\le\varepsilon\,\sigma_1(X_k)$ for $j=\bar l(\varepsilon)$. For (iii), the restricted matrix $M_k$ is symmetric, and its spectrum is contained in $E_k$, since a Galerkin restriction does not enlarge the spectral interval of a symmetric matrix. The RHS of \cref{eq:stage} has rank at most $R_k$. Hence, the argument for (ii) applies to $\widehat X_k$, which is the $k$th unfolding of $x^{(k-1)}$ by \cref{prop:galerkin}. The bound on the ranks of the output is the number of columns of $W_k$ in \cref{eq:W} together with (i).
\end{proof}

Statement (iii) shows that the sweep never leaves the class of tensors with displacement structure, which is why the ranks of the intermediate quantities are bounded in the same way as those of the solution. The bounds hold for every RHS of rank $R_k$, so the numerical ranks for a given RHS can be smaller, as we observe in \cref{sec:numerics_ranks}.

\Cref{thm:rank} completes the analysis for SPD operators. Together with \cref{cor:d,thm:trunc}, it shows that TT-fADI reaches a relative energy norm error of $\sqrt{d-1}\,\eshift$, up to the truncation term, with at most $\bar l(\eshift)$ shifts per stage and with TT ranks of at most $R_k\,\bar l(\eshift)$. Hence, the accuracy degrades only by the factor $\sqrt{d-1}$, the cost of each stage is independent of $d$, and the cost of the whole sweep grows linearly with $d$.

\subsection{Non-normal operators}
\label{sec:nonnormal}

The proof of \cref{thm:energy} uses the symmetry of the operators at two places: (1) the Pythagorean identity \cref{eq:pyth} requires that the Galerkin approximations are orthogonal projections, and (2) the bound \cref{eq:fadibound} of the fADI error requires that the spectrum controls $\norm{r(M_k)}_2$. Neither holds when the matrices $A_k$ are non-normal. In this subsection, we replace (1) by C\'ea's lemma~\cite{cea1964approximation} to provide an error bound in terms of the distances of the Galerkin approximations to the stage spaces. In addition, we replace (2) by a bound through fields of values in section~\SMtheory{} of the supplementary materials.

Let $H=\left(L+L\tr\right)/2$ be the symmetric part of $L=-\cA$. We assume that $H$ is positive definite, which holds when the symmetric parts of all $-A_k$ are positive definite, and we work in the norm $\norm{\cdot}_H$. The bilinear form $u\tr Lv$ is coercive with constant one in this norm, and its continuity constant is
\begin{equation}\label{eq:gamma}
\gamma=\norm{H^{-1/2}LH^{-1/2}}_2\ \ge1 .
\end{equation}
For normal $L$, we have $\gamma=\max_i|\lambda_i(L)|/\operatorname{Re}\lambda_i(L)$, and in general $\gamma\le\norm{L}_2\norm{H^{-1}}_2$. We further denote by $\gamma_k$ the continuity constant of the form restricted to $\cV_k$.

\begin{theorem}\label{thm:nonnormal}
Assume that the symmetric part $H$ of $L=-\cA$ is positive definite, let $\gamma$ and $\gamma_k$ be the continuity constants defined in and after \cref{eq:gamma}, and let $\delta_k=\dist_H\left(x^{(k-1)},\cV_k\right)$ denote the distance of $x^{(k-1)}$ to $\cV_k$ in the norm $\norm{\cdot}_H$. Then $\gamma_k\le\gamma$ for all $k$, and the output of \cref{alg:ttfadi} without the truncation of the singular values at the last stage satisfies
\begin{equation}\label{eq:perstage}
\norm{x-x_\TT}_H\le\sum_{k=1}^{d-1}\gamma_{k-1}\,\delta_k .
\end{equation}
\end{theorem}

\begin{proof}
Let $Q$ be an ON basis of $\cV_k$. The continuity constant of the restricted form is the norm of $(Q\tr HQ)^{-1/2}Q\tr LQ(Q\tr HQ)^{-1/2}=\widetilde Q\tr(H^{-1/2}LH^{-1/2})\widetilde Q$, where $\widetilde Q=H^{1/2}Q(Q\tr HQ)^{-1/2}$ has ON columns. Hence $\gamma_k\le\gamma$. By \cref{prop:galerkin}, $x^{(k-1)}$ is the solution of the problem restricted to $\cV_{k-1}$, and $x^{(k)}$ is its Galerkin approximation on $\cV_k\subset\cV_{k-1}$. C\'ea's lemma~\cite[Section~2.8]{brenner2008mathematical} for the restricted problem gives $\norm{x^{(k-1)}-x^{(k)}}_H\le\gamma_{k-1}\delta_k$, and \cref{eq:perstage} follows from the telescoping sum $x-x_\TT=\sum_{k=1}^{d-1}\left(x^{(k-1)}-x^{(k)}\right)$.
\end{proof}

For symmetric operators, $\gamma_k=1$ and \cref{eq:perstage} is the counterpart of \cref{thm:energy} with a sum in place of a root sum of squares, since the Pythagorean identity is not available in the proof. The bound shows that the errors of the stages add without amplification for non-normal operators as well, and that each of them is weighted by a single continuity constant. In contrast to the SPD case, where the order of the dimensions only enters through the cross-ratios that \cref{lem:cr} bounds uniformly, both $\gamma_{k-1}$ and $\delta_k$ depend on the stage spaces and hence on the order in which the dimensions are processed, so we examine the effect of the order numerically in \cref{sec:numerics_nonnormal}.

The distances $\delta_k$ only depend on the stage spaces $\cV_k$, and hence on the poles. In the SPD case, we bound them by the error of the fADI iterate, which is accurate because the Zolotarev shifts provide optimal zeros and optimal poles at the same time. For non-normal operators, the role of the spectrum is taken by the field of values $\fov(A)=\{z^*Az:\ z\in\C^n,\ \norm{z}_2=1\}$~\cite{eiermann1993fields,starke1993fields}, optimal pairs of zeros and poles are not known for such sets, and the fADI iterate can be inaccurate. This does not affect \cref{alg:ttfadi}, which computes the Galerkin approximations $x^{(k)}$ and never the fADI iterate. In section~\SMtheory{} of the supplementary materials, we bound $\delta_k$ by a rational approximation problem on the fields of values in which only the poles are prescribed. The resulting explicit bound is far above the errors that we observe, so we regard it as qualitative, and \cref{eq:perstage} is the main result for non-normal operators. A bound that explains the accuracy observed in \cref{sec:numerics_nonnormal} is left for future work.

Two practical points concern the shifts, and we discuss them in section~\SMtheory.3. First, the shifts are chosen for the fields of values of the operators and not for their spectra. Second, complex shifts are selected from a discrete set of candidate points on the boundaries of these sets, and the candidates have to resolve the region in which the two sets are close to each other, as we show in \cref{sec:numerics_nonnormal}.

\section{Numerical tests}
\label{sec:numerics}

In this section, we show the performance of \cref{alg:ttfadi} and verify the results of \cref{sec:analysis} on three types of problems: (1) SPD problems from discretized diffusion operators, (2) non-symmetric problems with real spectra from Fokker--Planck operators, and (3) non-normal problems from convection--diffusion operators. We also report the parallel performance of our implementation.

All experiments are carried out on the CPU nodes of the Perlmutter system at the National Energy Research Scientific Computing Center. Every node has two AMD EPYC 7763 processors with $64$ cores each and $512$~GB of memory. The code is linked with SuperLU\_DIST 9.3.0~\cite{li2003superlu,li2023newly} and uses the default options of SuperLU\_DIST without iterative refinement. We run one MPI process per core without threads.

Unless stated otherwise, we use $\eshift=\tol=10^{-12}$ and the exact inner solver of \cref{sec:stage}. For our experiments, we report three quantities: (1) the relative residual is $\norm{\cA x_\TT-f}_2/\norm{f}_2$ evaluated in TT arithmetic, (2) the relative $2$-norm error is measured against the solution computed with $\tol=10^{-14}$, and (3) the energy norm error is evaluated exactly in TT arithmetic through $e\tr Le=-\sum_{k=1}^{d}e\tr(I\otimes A_k\otimes I)e$ for the difference $e$ of two TT tensors. The TT ranks we report are those after a final rounding of the output at the tolerance $\tol$.

\subsection{Test problems}
\label{sec:numerics_problems}

We use five test problems, whose parameters are listed in \cref{tab:cases}. The RHSs are sums of two or three separable functions.
The Poisson problem uses one-dimensional finite difference Laplacians with Dirichlet boundary conditions on $n_k$ interior grid points, for which $\kappa_1\approx4(n_k+1)^2/\pi^2$. The domain is a box whose side lengths take the values $1$, $1.25$, $1.5$, and $1.75$ periodically in $k$, so the spectral intervals \cref{eq:intervals} differ between the dimensions. The harmonic problem is the shifted quantum harmonic oscillator $(E-H)x=f$ with a different frequency in every dimension. The OU problem is the resolvent equation of the Fokker--Planck operator of an Ornstein--Uhlenbeck process, discretized by central differences. Its matrices $A_k$ are non-symmetric with a real spectrum, and they are symmetrizable by a diagonal scaling. The heat step is one step of the implicit Euler method for the heat equation on the unit cube. In the graph problem, the matrices $A_k$ are shifted weighted Laplacians of nearest neighbor graphs of random points, with an unstructured sparsity pattern.
The Poisson problem is SPD with a known condition number, so we also use it with other values of $d$ and $n_k$ to verify the analysis in \cref{sec:numerics_dimension,sec:numerics_accuracy}. For parallel tests in \cref{sec:numerics_parallel}, we further use Poisson problems where $A_k$ is the five-point Laplacian on an $m\times m$ grid or the seven-point Laplacian on an $m\times m\times m$ grid, so that $n_k=m^2$ or $n_k=m^3$. Section~\SMproblems{} gives the full definitions of these problems.

In addition to these five problems, the tests for non-normal operators in \cref{sec:numerics_nonnormal} use convection--diffusion problems. They are given by the central difference discretization of $\epsilon_ku''-b_ku'$ on the unit interval with mesh size $h$, with the convection coefficients $b_k=1+0.5(k-1)$. The resulting matrices are not normal, and their fields of values are ellipses, as described in section~\SMtheory.3{} of the supplementary materials. We parametrize these problems by the mesh P\'eclet number $\Pe=b_kh/\epsilon_k$, and we choose $\epsilon_k$ such that $\Pe$ is the same for all $k$. For the central difference discretization, the ratio of the imaginary to the real semi-axis of these ellipses equals $\Pe/2$, so $\Pe$ measures how far the problem is from the symmetric case.

\begin{table}[htb]
\centering\small
\caption{Test problems at $\eshift=\tol=10^{-12}$. The columns give the range of the number of shifts $l_k$ over the stages, the largest cross-ratio of $E_k$ and $F_k$, the bound $\max_kR_kl_k$ of \cref{thm:rank}, and the largest TT rank after rounding.}
\label{tab:cases}
\begin{tabular}{lcccccc}
\toprule
problem & $d$ & $n_k$ & $l_k$ & largest cross-ratio & $\max_kR_kl_k$ & largest TT rank\\
\midrule
Poisson & 8 & 16 & 15--19 & 30 & 38 & 26\\
Harmonic & 12 & 32 & 15--19 & 35 & 38 & 18\\
OU & 8 & 64 & 22--25 & 272 & 50 & 25\\
Heat step & 10 & 64 & 21--24 & 214 & 72 & 41\\
Graph & 4 & 1000 & 13 & 5.1 & 26 & 15\\
\bottomrule
\end{tabular}
\end{table}

\subsection{Independence of the dimension}
\label{sec:numerics_dimension}

For the Poisson problem with $n_k=16$, the largest cross-ratio of $E_k$ and $F_k$ over the stages agrees with the bound $(1+\kappa_1)^2/(4\kappa_1)\approx30$ of \cref{lem:cr} for $d=8$, $16$, and $24$. The cross-ratios decrease toward the ends of the tensor train, as predicted by \cref{eq:crt}, and the number of shifts per stage stays between $12$ and $19$ when $d$ grows from $8$ to $24$, as shown in section~\SMspd.1.

\Cref{tab:dind} reports the residual, ranks, and total number of sparse solves for the Poisson problem with $n_k=16$ and increasing $d$. The residual stays between $3.6\times10^{-12}$ and $9.0\times10^{-12}$, without any growth in $d$, which is consistent with \cref{cor:d}. The ranks do not grow with $d$ either, in agreement with \cref{thm:rank}. In contrast, the number of sparse solves grows linearly with $d$.

\begin{table}[htb]
\centering\small
\caption{Poisson problem with $n_k=16$ and $R_k=2$ at $\eshift=\tol=10^{-12}$ for increasing $d$.}
\label{tab:dind}
\setlength{\tabcolsep}{3pt}\footnotesize
\begin{tabular}{lcccccc}
\toprule
$d$ & 8 & 10 & 12 & 16 & 20 & 24\\
\midrule
relative residual & $5.0\times10^{-12}$ & $4.4\times10^{-12}$ & $3.6\times10^{-12}$ & $9.0\times10^{-12}$ & $6.7\times10^{-12}$ & $6.4\times10^{-12}$\\
largest TT rank & 26 & 26 & 25 & 23 & 18 & 17\\
sparse solves & 2887 & 4162 & 4978 & 6681 & 8208 & 9415\\
\bottomrule
\end{tabular}
\end{table}

\subsection{Accuracy and conditioning}
\label{sec:numerics_accuracy}

\begin{figure}[htb]
\centering
\includegraphics[width=0.7\textwidth]{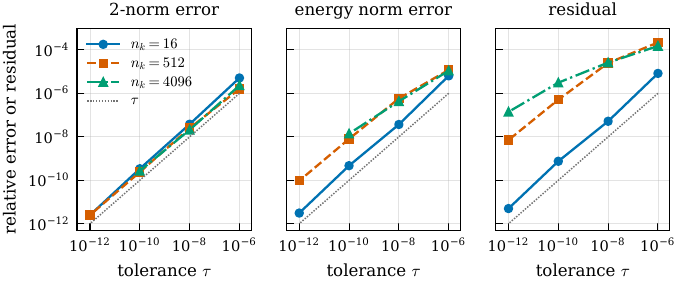}
\caption{Relative $2$-norm error, energy norm error, and residual of TT-fADI against the tolerance $\eshift=\tol$ for Poisson problems. The problem with $n_k=16$ has $d=8$, and the other two have $d=5$. The errors are measured against the solution with $\tol=10^{-14}$. The dotted line is the tolerance. The errors for $n_k=4096$ at $\tol=10^{-12}$ are omitted, since solutions with tolerances between $10^{-12}$ and $10^{-16}$ agree only to about $5\times10^{-11}$ for this mode size, which is the rounding level of the shifted solves.}
\label{fig:tolerance}
\end{figure}

Next, we study the dependence of the error on the tolerance and on the condition number. \Cref{fig:tolerance} shows the $2$-norm error, the energy norm error, and the residual for Poisson problems with three mode sizes. The $2$-norm error is between $1.6$ and $5.1$ times the tolerance for every mode size, so it does not depend on the condition number, which varies by more than four orders of magnitude. The energy norm error agrees with the $2$-norm error for $n_k=16$, and it is larger by a factor between $5$ and $50$ for $n_k=512$ and $n_k=4096$. This is the behavior described by \cref{thm:trunc}. The shift error is controlled in the energy norm, and the truncation is Euclidean, so its contribution to the energy norm error grows with the condition number. The growth is far below the worst case factor $\kappa(L)^{1/2}$, which is $330$ and $2600$ for the two larger mode sizes.

The residuals behave differently. For $n_k=16$, the relative residual is five to eight times the tolerance, whereas for $n_k=512$ and $n_k=4096$ it is $7.1\times10^{-9}$ and $1.4\times10^{-7}$ at $\tol=10^{-12}$. The reason is that the residual $r=f-\cA x_\TT$ of an SPD problem satisfies $\norm{L^{-1/2}r}_2=\norm{x-x_\TT}_L$, so \cref{thm:energy,thm:trunc} control the residual in the norm induced by $L^{-1}$, and the relative residual in the Euclidean norm can exceed the relative energy norm error by the factor $\kappa(L)^{1/2}$. Hence, the Euclidean residual is not a reliable accuracy indicator for ill-conditioned problems, and we report the error against a solution with a tighter tolerance instead.

\subsection{TT ranks and comparison with AMEn}
\label{sec:numerics_ranks}
\label{sec:numerics_amen}

\Cref{tab:cases} shows that the largest TT rank of the output is roughly between one half and two thirds of the bound $\max_kR_kl_k$ of \cref{thm:rank}. This gap is expected, since the bound covers all RHSs of rank $R_k$. For the Poisson problem with $d=4$ and $n_k=16$, the singular values of the stage solution $\widehat X_2$ decay geometrically at about $1.6$ times the rate of the bound, as shown in section~\SMspd.3. At this stage, the pivoted QR factorization keeps $25$ columns, while the numerical rank at the tolerance is $21$. Hence, the sweep finds the TT $\varepsilon$-ranks of the solution up to a moderate factor, and the rounding removes the excess.

We compare TT-fADI with the AMEn method~\cite{dolgov2014alternating} on the five test problems of \cref{tab:cases}. We use the compiled AMEn implementation of the ttpy package, version 1.2.1, with the operator given as a TT matrix of ranks two, an initial guess of rank one, a rank enrichment of four per sweep, at most $40$ sweeps, and the default values of all other parameters. Both methods are run on a single core of the same compute node, and we report the smallest runtime of three runs. The tolerance of AMEn is a target for the residual, and we run it with the targets $10^{-12}$ and $10^{-8}$. \Cref{tab:amen} reports the runtime, the residual, and the largest TT rank.

\begin{table}[htb]
\centering\small
\caption{Serial runtime in seconds, relative residual, and largest TT rank of TT-fADI with final rounding at $\eshift=\tol=10^{-12}$ and of AMEn with two residual targets. The residuals of AMEn vary between repeated runs by up to a factor of $1.7$.}
\label{tab:amen}
\setlength{\tabcolsep}{3pt}
\begin{tabular}{llccccc}
\toprule
 & & Poisson & Harmonic & OU & Heat step & Graph\\
\midrule
time & TT-fADI & 0.09 & 0.17 & 0.34 & 0.64 & 1.00\\
 & AMEn, $10^{-12}$ & 0.20 & 0.27 & 2.26 & 6.94 & 8.88\\
 & AMEn, $10^{-8}$ & 0.05 & 0.09 & 0.82 & 1.54 & 3.55\\
\midrule
residual & TT-fADI & $5.0\times10^{-12}$ & $1.8\times10^{-11}$ & $2.4\times10^{-11}$ & $1.0\times10^{-10}$ & $1.8\times10^{-11}$\\
 & AMEn, $10^{-12}$ & $2.4\times10^{-13}$ & $2.9\times10^{-13}$ & $4.1\times10^{-13}$ & $5.1\times10^{-13}$ & $4.0\times10^{-13}$\\
 & AMEn, $10^{-8}$ & $2.6\times10^{-9}$ & $3.1\times10^{-9}$ & $3.1\times10^{-9}$ & $5.6\times10^{-9}$ & $3.3\times10^{-9}$\\
\midrule
TT rank & TT-fADI & 26 & 18 & 25 & 41 & 15\\
 & AMEn, $10^{-12}$ & 26 & 18 & 25 & 38 & 16\\
 & AMEn, $10^{-8}$ & 17 & 12 & 17 & 24 & 9\\
\bottomrule
\end{tabular}
\end{table}

With the target $10^{-12}$, AMEn returns the TT ranks of TT-fADI for the Poisson, harmonic, and OU problems, and the ranks differ by one for the graph problem and by three for the heat step. We attribute these differences to the rounding, which acts on singular values of the size of the errors of the two solutions. An exponential sum approximation of $\cA^{-1}$~\cite{grasedyck2004existence} and a preconditioned TT-GMRES method~\cite{dolgov2013ttgmres} return the same ranks up to such differences, as reported in section~\SMspd.3. The residuals of AMEn are smaller, between $2\times10^{-13}$ and $5\times10^{-13}$, compared to between $5\times10^{-12}$ and $1\times10^{-10}$ for TT-fADI, since AMEn reduces the residual iteratively, while TT-fADI is a direct method with a prescribed truncation tolerance and no control of the residual. The runtime of TT-fADI is smaller by a factor between $1.6$ and $11$, where the smallest factors belong to the Poisson and harmonic problems, which have small mode sizes. When AMEn is run with the looser target $10^{-8}$, for which its residuals are between $3\times10^{-9}$ and $6\times10^{-9}$ and its ranks are smaller, it is about twice as fast as TT-fADI at $\tol=10^{-12}$ for the Poisson and harmonic problems, and slower by a factor between $2.4$ and $3.6$ for the other three. One reason for the larger factors is that TT-fADI only solves sparse linear systems of size $n_k$ and never forms a local system of size $r_{k-1}n_kr_k$, whereas AMEn solves such local systems in every sweep.

\subsection{Parallel performance}
\label{sec:numerics_parallel}

We now turn to the parallel implementation of \cref{sec:parallel}. We use $P$ processes and divide them into groups. The groups work on different shifted systems at the same time, and the processes of a group share the distributed factorizations of SuperLU\_DIST. For a stage with only a few systems, the $P$ processes are divided into a smaller number of groups with more processes each, so that the processes are not idle. All times are wall-clock times of the sweep in \cref{alg:ttfadi}, including the symbolic factorizations, and excluding the input, the final rounding, and the evaluation of the residual.

\begin{figure}[htb]
\centering
\includegraphics[width=0.7\textwidth]{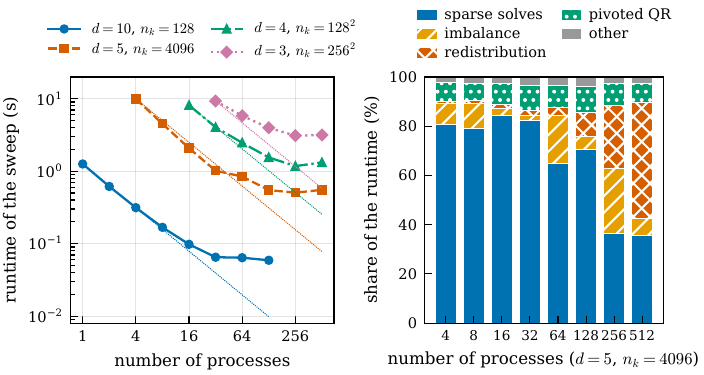}
\caption{Strong scaling for one- and two-dimensional operators at $\eshift=\tol=10^{-12}$ with one process per group. Left: runtime of the sweep, where the thin dotted lines indicate ideal scaling. Right: shares of the sparse solves, the waiting time caused by the imbalance between the groups, the redistribution, and the pivoted QR factorization in the runtime for the Poisson problem with $d=5$ and $n_k=4096$.}
\label{fig:scalingsmall}
\end{figure}

When the matrices $A_k$ come from one- or two-dimensional operators, a factorization is inexpensive, so every group consists of one process, and the parallelism comes from the independence of the shifted systems alone. \Cref{fig:scalingsmall} shows the runtime for two such Poisson problems, with $d=10$ and $n_k=128$ and with $d=5$ and $n_k=4096$, and for two problems with two-dimensional operators, with $d=4$ and $n_k=128^2$ and with $d=3$ and $n_k=256^2$. These runs distribute the $P$ processes evenly over four nodes, which is faster than packing them on full nodes for $P\le256$, as reported in section~\SMparallel.

For $d=10$ and $n_k=128$, the runtime decreases from $1.26$ seconds on one process to $0.098$ seconds on $16$ processes, with an efficiency of $80\%$, and to $0.059$ seconds on $128$ processes. For $d=5$ and $n_k=4096$, it decreases from $9.97$ seconds on four processes to $1.02$ seconds on $32$ processes and to $0.51$ seconds on $256$ processes. The problems with two-dimensional operators behave in the same way. The right panel of \cref{fig:scalingsmall} explains the saturation. The sparse solves account for $81\%$ of the runtime on four processes and scale with the number of processes, whereas the redistribution of the solutions from the groups to the block row layout does not decrease with $P$ and amounts to $47\%$ of the runtime on $512$ processes. For this problem, the speedup of $9.8$ from four to $32$ processes exceeds the ideal value of eight. The reason is the overhead of SuperLU\_DIST for these small matrices, which depends on the memory management and on the binding of the processes to the cores, and which is larger on four processes. In additional tests with a smaller work array in SuperLU\_DIST and with every process bound to one core, the speedup is $7.3$. In summary, for the two problems with tridiagonal matrices, the complete solution of a problem with $10^{18}$ to $10^{21}$ unknowns takes about half a second or less with $128$ to $256$ processes, and a larger number of processes is useful only when the factorizations are more expensive.

When $A_k$ is the Laplacian on an $m\times m\times m$ grid, the triangular factors of a shifted matrix have $O\left(n_k^{4/3}\right)$ nonzero entries, and a single factorization is expensive enough to be distributed. We consider $d=3$, which is a Poisson problem in nine dimensions, with $R_k=2$ and $\eshift=\tol=10^{-8}$. For $m=64$, we have $n_k=262{,}144$, the solution has $1.8\times10^{16}$ entries, and the sweep requires about $450$ sparse factorizations. For $m=100$, we have $n_k=10^6$, the solution has $10^{18}$ entries, and the sweep requires about $520$ factorizations. The largest TT ranks after rounding are $16$ and $15$, and the relative residuals are $6.1\times10^{-7}$ and $8.0\times10^{-7}$, independently of the number of processes. These are $61$ and $80$ times the tolerance. This is the level expected from \cref{sec:numerics_accuracy}, since the Euclidean residual can exceed the energy norm error by the factor $\kappa(L)^{1/2}$, which is $41$ and $64$ for the condition numbers $1.7\times10^3$ and $4.1\times10^3$ of the two operators.

\begin{figure}[htb]
\centering
\includegraphics[width=0.7\textwidth]{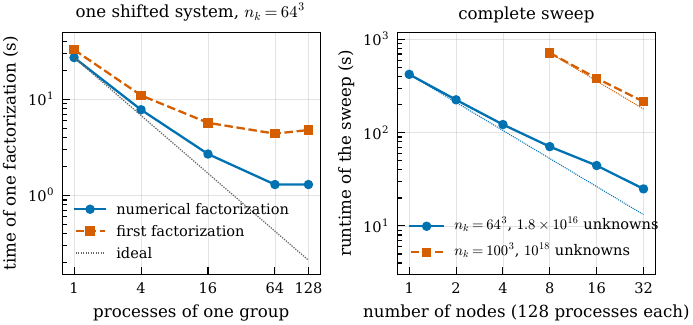}
\caption{Three-dimensional operators with $d=3$ and $\eshift=\tol=10^{-8}$. Left: time of one sparse factorization for $n_k=64^3$ against the number of processes of the group, on one node. The first factorization includes the ordering and the symbolic factorization. Right: runtime of the sweep against the number of nodes with $128$ processes per node. The thin dotted lines indicate ideal scaling.}
\label{fig:scaling3d}
\end{figure}

The left panel of \cref{fig:scaling3d} shows the time of one factorization of a shifted matrix with $m=64$ on one node. The numerical factorization takes $27.2$ seconds on one process and $1.3$ seconds on $64$ processes, and the factors of one matrix occupy $2.1$~GB. With one process per group, every process holds complete factors, which requires $5.3$~GB per process and exceeds the memory of a node with $128$ processes. Hence, for operators of this size, the distributed factorization is required. Groups of $4$ and of $16$ processes are equally fast within $2\%$, and groups of $64$ processes are slower by $30\%$, since the parallel efficiency of a single factorization is lower than that of independent factorizations. We use $16$ processes per group, which keeps the memory at $2.2$~GB per process for $m=64$ and at $3$~GB for $m=100$. Section~\SMparallel{} reports these comparisons.

The right panel of \cref{fig:scaling3d} shows the runtime of the sweep on $1$ to $32$ nodes with $128$ processes each. For $m=64$, the runtime decreases from $423$ seconds on one node to $25$ seconds on $32$ nodes with $4096$ processes, with a parallel efficiency of $75\%$ on eight nodes and $53\%$ on $32$ nodes. On $32$ nodes, a group of $16$ processes has only one or two factorizations in the last stage, which is the limit of the granularity of this problem, and the time of $25$ seconds is obtained with groups of $8$ processes, as reported in section~\SMparallel. For $m=100$, we use $8$ to $32$ nodes, and the runtime decreases from $718$ seconds on eight nodes to $216$ seconds on $32$ nodes, with an efficiency of $83\%$. Within one node, the throughput of the factorizations is limited by the memory bandwidth and not by the number of cores, as shown in section~\SMparallel, so the number of nodes is the relevant parameter for the scalability of the method.

\subsection{Non-symmetric and non-normal problems}
\label{sec:numerics_nonnormal}

The OU problem has non-symmetric matrices $A_k$ with a real spectrum, and it requires no special treatment. With the real Zolotarev shifts for the spectral intervals, TT-fADI reaches a residual of $2.4\times10^{-11}$ and the same TT rank as AMEn, as reported in \cref{tab:amen}.

In contrast, the convection--diffusion problems require the treatment of \cref{sec:nonnormal}, although their matrices also have real spectra for $\Pe<2$, and we use them to illustrate its two main points. The first point concerns the difference between the fADI iterate and the Galerkin approximation. Recall that \cref{alg:ttfadi} never forms the fADI iterate, which only serves as the comparison element in the analysis of \cref{sec:energy}. For the SPD problems, the fADI iterate is accurate as well, as shown in section~\SMspd.2 of the supplementary materials, but for the non-normal problems it is not. For the convection--diffusion problem with $d=2$ and $n=256$, which is a single Sylvester equation, section~\SMnonnormal.1 shows that, with real shifts for the real projections of the fields of values, the residual of the Galerkin approximation is three to five orders of magnitude smaller than that of the fADI iterate with the same shifts. Inside the sweep for $\Pe=1$, $d=3$, and $n_k=64$, section~\SMnonnormal.2 reports that the fADI iterate of a stage has a relative error of up to $7.8\times10^{-5}$, while the Galerkin approximation on the same stage space differs from the stage solution by at most $5.1\times10^{-9}$. Hence, the lower accuracy of the fADI iterate for these problems does not carry over to TT-fADI, which reaches a residual of $3.5\times10^{-10}$ for $\Pe=0.2$, $d=4$, and $n_k=64$ with real shifts. If we instead run the recurrence \cref{eq:fadi} at every stage and take the last two cores from the fADI iterate as in~\cite{shi2021compressibility}, the residual is larger by a factor of $3$ for this problem, and by factors of $18$ and $64$ for $d=8$, $n_k=128$ and for $d=6$, $n_k=256$, as reported in the same section.

The second point concerns the shifts. Real shifts for the real projections of the fields of values ignore the imaginary extent of these sets. With them, the residual of the sweep grows to $9.0\times10^{-8}$ for $\Pe=0.2$, $d=8$, $n_k=128$ and to $1.8\times10^{-6}$ for $d=6$, $n_k=256$, as reported in section~\SMnonnormal.2. Section~\SMnonnormal.3 shows that the truncation contributes to this growth. For small problems with $d=3$ and $n_k=64$, the constant $C_0$ of \cref{thm:trunc} is $67$ for $\Pe=0.2$ and of order $10^4$ for $\Pe=1$, and the truncation loss reaches $9.6\,\tol$ and $2\times10^3\,\tol$. The truncation does not explain all of the growth, however, since the two residuals only decrease to $4.3\times10^{-9}$ and $1.0\times10^{-7}$ when the truncation tolerance is lowered to $10^{-15}$. The remaining part decreases with more real shifts, but only to $8.4\times10^{-10}$ and $1.9\times10^{-8}$, so we attribute it to the real shifts themselves. We therefore use complex shifts, which are selected as Leja--Bagby points~\cite{starke1991optimal} from a set of candidate points on the boundaries of the ellipses $E_k$ and $F_k$. The candidate set turns out to be decisive. Near the origin, the two ellipses are separated by a gap that is much smaller than their radii of curvature, and candidate points that are equispaced in the angle of the parametrization do not resolve this region. As described in section~\SMtheory.3, we add candidate points that are graded toward the two vertices that face each other. \Cref{tab:complex} reports the results for nine problems in the natural order of the dimensions. Eight of them use central differences. The last one uses first-order upwind differences with $\Pe=20$, as defined in section~\SMnonnormal.1. With the graded candidates, the residual is between $6.2\times10^{-11}$ and $4.1\times10^{-10}$ for all nine problems. This is at or below the level of SPD problems of the same size, for which the residuals are between $8.8\times10^{-11}$ and $1.7\times10^{-9}$, as listed in section~\SMnonnormal.6. With the equispaced candidates alone, it deteriorates to between $3.2\times10^{-4}$ and $8.2\times10^{-2}$ for the four largest problems.

\begin{table}[htb]
\centering\small
\caption{TT-fADI with complex shifts at $\eshift=\tol=10^{-12}$ for convection--diffusion problems, in the natural order of the dimensions: range of the number of shifts over the stages, number of sparse solves, largest TT rank after rounding, and relative residual for the graded candidate points, and relative residual for the equispaced candidate points only. The last row is the upwind discretization.}
\label{tab:complex}
\begin{tabular}{cccccccc}
\toprule
 & & & \multicolumn{4}{c}{graded candidates} & equispaced\\
\cmidrule(lr){4-7}\cmidrule(lr){8-8}
$\Pe$ & $d$ & $n_k$ & $l_k$ & sparse solves & rank & residual & residual\\
\midrule
0.2 & 3 & 64 & 54--58 & 808 & 20 & $8.7\times10^{-11}$ & $8.3\times10^{-11}$\\
0.2 & 4 & 64 & 52--60 & 1744 & 25 & $1.0\times10^{-10}$ & $1.0\times10^{-10}$\\
0.2 & 3 & 256 & 92--94 & 1583 & 26 & $4.1\times10^{-10}$ & $2.7\times10^{-9}$\\
0.2 & 4 & 256 & 94--98 & 3467 & 31 & $3.5\times10^{-10}$ & $2.7\times10^{-7}$\\
0.2 & 6 & 256 & 90--98 & 7149 & 33 & $3.6\times10^{-10}$ & $3.2\times10^{-4}$\\
1 & 3 & 256 & 126--138 & 2094 & 33 & $1.2\times10^{-10}$ & $1.2\times10^{-7}$\\
1 & 8 & 128 & 88--128 & 12980 & 42 & $6.2\times10^{-11}$ & $9.1\times10^{-4}$\\
1 & 6 & 256 & 114--142 & 10788 & 40 & $9.2\times10^{-11}$ & $8.2\times10^{-2}$\\
20 & 8 & 128 & 92--150 & 15550 & 45 & $6.8\times10^{-11}$ & $5.1\times10^{-3}$\\
\bottomrule
\end{tabular}
\end{table}

The order of the dimensions has no significant effect. For $\Pe=0.2$, $d=6$, and $n_k=256$, nine orders of the dimensions give residuals between $3.1\times10^{-10}$ and $5.1\times10^{-10}$, as reported in section~\SMnonnormal.5. The accuracy of the complex shifts comes at the cost of a larger number of shifts. For $n_k=256$, a stage requires $90$ to $142$ complex shifts, compared to the $31$ to $35$ real Zolotarev shifts that \cref{eq:lcount} gives for the real extents of the same sets. The accuracy does not rely on the smoothness of the RHS, since RHSs with random TT cores give residuals between $1.3\times10^{-11}$ and $9.9\times10^{-11}$ for five of these problems, as reported in section~\SMnonnormal.6. In summary, for non-normal problems we recommend the rational Krylov basis with complex shifts on the fields of values, selected from candidate points that resolve the gap between the two sets, with which a single sweep in any order of the dimensions reaches the accuracy of the SPD problems.

\section*{Acknowledgments}
\emph{Disclosure on AI use.} Large language models are used to assist in the development of the theoretical results, in the implementation and the numerical experiments, and in the drafting and editing of the manuscript. All mathematical statements, proofs, code, numerical results, and references are verified by the author. The author assumes responsibility for all content.

\bibliographystyle{siamplain}
\bibliography{references}

\end{document}


\maketitle

These supplementary materials use the notation of the main manuscript. \Cref{sec:appendix} contains the analysis for non-normal operators behind section~4.4. \Cref{sec:sm_problems} defines the test problems. \Cref{sec:sm_spd} reports additional results for the experiments on the dimension, the accuracy, and the TT ranks, \cref{sec:sm_parallel} for the parallel performance, and \cref{sec:sm_nonnormal} for the non-normal problems.

\section{Analysis for non-normal operators}
\label{sec:appendix}

This section contains the analysis behind section~4.4. We first bound the distance of a stage solution to the stage space through fields of values, we then derive an explicit error bound from Theorem~4.7, and we finally discuss the choice of the shifts.

\subsection{Fields of values and the stage space}
\label{sec:app_fov}

Let $\fov(A)=\{z^*Az:\ z\in\C^n,\ \norm{z}_2=1\}$ denote the field of values of a matrix $A$, which takes the role of the spectrum for non-normal matrices~\cite{eiermann1993fields,starke1993fields}. The next lemma locates the fields of values of the two coefficient matrices of the stage equation.

\begin{lemma}\label{lem:fov}
We have $\fov(A\oplus B)=\fov(A)+\fov(B)$ for square matrices $A$ and $B$, and $\fov(Q^*AQ)\subset\fov(A)$ for every matrix $Q$ with ON columns. Consequently,
\begin{equation}\label{eq:EFfov}
\fov(M_k)\subset E_k:=\sum_{j\le k}\fov(A_j),\qquad \fov(-B_k)\subset F_k:=-\sum_{j>k}\fov(A_j).
\end{equation}
\end{lemma}

\begin{proof}
Let $z$ be a unit vector, and let $\sum_i\sigma_iu_iv_i^*$ be the singular value decomposition of its reshaping into a matrix. Then $z^*(A\oplus B)z=\sum_i\sigma_i^2(u_i^*Au_i+v_i^*Bv_i)$ with $\sum_i\sigma_i^2=1$, which is a convex combination of elements of the convex set $\fov(A)+\fov(B)$. The reverse inclusion follows from vectors of the form $u\otimes v$. $\fov(Q^*AQ)\subset\fov(A)$ holds since $Qz$ is a unit vector whenever $z$ is. We refer to~\cite[Chapters~1 and~4]{horn1991topics} for these properties.
\end{proof}

From now on, $E_k$ and $F_k$ denote the sets in \cref{eq:EFfov}, which coincide with \textup{(2.4)} when $A_k$ are symmetric. The field of values controls rational functions of a non-normal matrix. From~\cite{crouzeix2017numerical}, every rational function $r$ without poles in $\fov(A)$ satisfies
\begin{equation}\label{eq:crouzeix}
\norm{r(A)}_2\le\left(1+\sqrt2\right)\sup_{z\in\fov(A)}|r(z)| .
\end{equation}
Together with \cref{lem:fov}, this bounds $\norm{r(M_k)}_2$ by the supremum of $|r|$ on $E_k$, which replaces the spectral bound of the SPD case. The next lemma bounds the distance of the stage solution to the stage space. In contrast to \textup{(2.11)}, it involves the poles only.

\begin{lemma}\label{lem:free}
Let $q(z)=\prod_{j=1}^{l}(z-q_j)$ with distinct poles $q_j\notin E_k$, let $W_k$ be the rational Krylov basis \textup{(3.4)} for these poles, and define
\begin{equation}\label{eq:ztilde}
\widetilde Z_l(E_k,F_k;q)=\min_{\deg p\le l}\ \frac{\sup_{z\in E_k}|p(z)/q(z)|}{\inf_{z\in F_k}|p(z)/q(z)|},
\end{equation}
where the minimum is taken over polynomials $p$. Then there is a matrix $C$ such that
\begin{equation}\label{eq:free}
\norm{\widehat X_k-W_kC}\le\left(1+\sqrt2\right)^2\ \widetilde Z_l(E_k,F_k;q)\,\norm{\widehat X_k}
\end{equation}
holds in the spectral and in the Frobenius norm. Moreover, $\widetilde Z_l(E_k,F_k;q)=Z_l(E_k,F_k)$ if the $q_j$ are the poles of the minimizer in \textup{(2.5)}.
\end{lemma}

\begin{proof}
By continuity, it suffices to consider monic polynomials $p$ of degree $l$ whose zeros $p_1,\dots,p_l$ lie outside $F_k$ and differ from the poles. The fADI iterate with these zeros and with the poles $q_j$ has the form $W_kC$ by \textup{(2.12)}, and its error is $r(M_k)\widehat X_kr\left(-B_k\tr\right)^{-1}$ with $r=p/q$ by \textup{(2.10)}. By \cref{eq:crouzeix} and \cref{lem:fov}, $\norm{r(M_k)}_2\le\left(1+\sqrt2\right)\sup_{E_k}|r|$ and $\norm{r\left(-B_k\tr\right)^{-1}}_2\le\left(1+\sqrt2\right)/\inf_{F_k}|r|$. Minimizing over $p$ proves \cref{eq:free}, and the last claim follows from the definitions.
\end{proof}

\Cref{lem:free} involves only the poles $q_j$, since the numerator $p$ in \cref{eq:ztilde} is free. This distinction has no consequence for symmetric operators, where the Zolotarev shifts provide optimal zeros and optimal poles at the same time, and the fADI iterate itself attains the error $Z_l(E_k,F_k)$. For non-normal operators, the sets $E_k$ and $F_k$ are convex sets in the complex plane, for which the minimizer of \textup{(2.5)} is not known, and the shifts used in practice are not optimal pairs. The fADI iterate \textup{(2.9)} then corresponds to one particular numerator, and its error can be large. In contrast, the Galerkin approximation on the stage space is quasi-optimal in that space, so it is as accurate as the best numerator for the given poles. Rational Galerkin projections for a single Sylvester equation are analyzed from this point of view in~\cite{beckermann2011error}. \Cref{sec:sm_twod,sec:sm_stages} show this difference numerically.

\subsection{An explicit error bound}
\label{sec:app_proof}

To bound the distances $\delta_k$ explicitly, we combine Theorem~4.7 with \cref{lem:free}.

\begin{theorem}\label{thm:explicit}
Let the assumptions of Theorem~4.7 hold, and let $E_k$ and $F_k$ be the sets in \cref{eq:EFfov}. If no truncation takes place in Algorithm~3.1, then
\begin{equation}\label{eq:nonnormal}
\norm{x-x_\TT}_H\le\gamma^2\left(1+\sqrt2\right)^2\,\kappa(H)^{1/2}\sum_{k=1}^{d-1}\zeta_k\,\norm{x}_H ,
\end{equation}
where $\zeta_k=\widetilde Z_{l_k}(E_k,F_k;q^{(k)})$ for $k\le d-2$, and $\zeta_{d-1}=\sup_{E_{d-1}}|r_{l_{d-1}}|/\inf_{F_{d-1}}|r_{l_{d-1}}|$ for the rational function $r_{l_{d-1}}$ in \textup{(2.10)} with the shifts of the last stage.
\end{theorem}

\begin{proof}
The stability of Galerkin approximations gives $\norm{x^{(k-1)}}_H\le\gamma\norm{x}_H$. For $k\le d-2$, recall that $\widehat X_k$ contains the coordinates of $x^{(k-1)}$ in the ON basis $Q_{\le k-1}$, so that $\norm{\widehat X_k}_F=\norm{x^{(k-1)}}_2$. Without truncation, the matrix $W_kC$ of \cref{lem:free} corresponds to an element $v\in\cV_k$, and \cref{eq:free} in the Frobenius norm gives
\[
\norm{x^{(k-1)}-v}_2\le\left(1+\sqrt2\right)^2\,\zeta_k\,\norm{x^{(k-1)}}_2.
\]
For $k=d-1$, the fADI iterate itself is such an element of the two-sided space. The conversion between $\norm{\cdot}_2$ and $\norm{\cdot}_H$ on both sides costs the factor $\kappa(H)^{1/2}$. Together, these bounds give $\delta_k\le\gamma\left(1+\sqrt2\right)^2\kappa(H)^{1/2}\zeta_k\norm{x}_H$, and the claim follows from \textup{(4.10)} with $\gamma_{k-1}\le\gamma$.
\end{proof}

If $A_k$ are normal but not symmetric, then $\gamma=1/\cos\theta$, where $\theta$ is the largest argument of an eigenvalue of $L$. The factor $\left(1+\sqrt2\right)^2$ in \cref{eq:nonnormal} remains in this case, since the restricted matrices $\widehat A_{k-1}$ in $M_k$ are in general not normal. The explicit bound \cref{eq:nonnormal} is pessimistic. For the convection--diffusion problems of section~5.6 with $n_k=256$, \cref{sec:sm_order} reports $\gamma$ between $8$ and $41$ and $\kappa(H)=2.7\times10^4$, so the prefactor is of order $10^5$ to $10^6$. Moreover, $\zeta_k\ge Z_{l_k}(E_k,F_k)$, and \cref{sec:app_shifts} shows that the Zolotarev numbers of the fields of values of these problems decrease slowly with the number of shifts. For these problems, \cref{eq:nonnormal} is therefore far above the observed errors. We regard it as a qualitative statement: the error of the sweep is controlled by the stage spaces, and hence by the poles.

\subsection{Choice of the shifts}
\label{sec:app_shifts}

For non-normal problems, the Zolotarev shifts for the spectral intervals are not adequate, since the relevant sets are the fields of values. We use two options. The first one applies the real Zolotarev shifts to the real projections of $E_k$ and $F_k$, which are the spectral intervals of the symmetric parts. By \cref{lem:free}, the resulting poles are effective as long as the imaginary extent of the sets is small relative to their distance. The second one uses complex shifts on the sets themselves, which requires a description of the fields of values. We give it for the non-normal test problems of section~5.1, which are convection--diffusion operators $\epsilon_ku''-b_ku'$ on the unit interval, discretized by central differences on a uniform grid with mesh size $h$. In this case, $A_k$ is the tridiagonal Toeplitz matrix with diagonal entries $-2\epsilon_k/h^2$ and off-diagonal entries $\epsilon_k/h^2\pm b_k/(2h)$, and its field of values is the ellipse with center $-2\epsilon_k/h^2$, real semi-axis $\alpha=(2\epsilon_k/h^2)\cos(\pi/(n_k+1))$, and imaginary semi-axis $\beta=(b_k/h)\cos(\pi/(n_k+1))$. We call the ratio $\beta/\alpha$ of the two semi-axes the aspect ratio of the ellipse. It equals $\Pe/2$ for the mesh P\'eclet number $\Pe=b_kh/\epsilon_k$, and it is zero for a symmetric matrix. If all $A_k$ are equal, the Minkowski sums in \cref{eq:EFfov} are the scaled ellipses $E_k=k\,\fov(A_1)$ and $F_k=-(d-k)\,\fov(A_1)$, so the rational approximation problem again depends on $d$ only through the relative position $k/d$ of the stage. When the $A_k$ differ but their ellipses have the same aspect ratio, as in section~5.6, the sums are again ellipses with this aspect ratio. We select the zeros and poles as Leja--Bagby points on these two ellipses~\cite{bagby1969interpolation,starke1991optimal}. Their asymptotic convergence rate is determined by the capacity of the condenser formed by the two sets~\cite{gonchar1969zolotarev}, and explicit bounds for such sets are given in~\cite{rubin2022bounding}.

For a rational function $r$ and two sets $E$ and $F$, we write
\begin{equation}\label{eq:ratio}
\eta(r;E,F)=\frac{\sup_{z\in E}|r(z)|}{\inf_{z\in F}|r(z)|},
\end{equation}
so that the Zolotarev number \textup{(2.5)} is the minimum of $\eta(r;E,F)$ over $r\in\mathcal{R}_{l,l}$. This quantity controls the accuracy of a stage. By the proof of \cref{lem:free}, the fADI iterate with the rational function $r$ has a relative error of at most $(1+\sqrt2)^2\,\eta(r;E_k,F_k)$, and the constant $\zeta_k$ in \cref{thm:explicit} satisfies $\zeta_k\le\eta(r;E_k,F_k)$ for the selected rational function $r$. Hence, shifts with $\eta(r;E_k,F_k)\le\eshift$ guarantee an accurate stage, and we select them by this criterion. In the implementation, the zeros and the poles are selected greedily from finite sets of candidate points on the boundaries of $E_k$ and $F_k$, in complex conjugate pairs. The selection stops when the resulting rational function $r$ satisfies $\eta(r;E,F)\le\eshift$, where $E$ and $F$ are the sets of candidate points. The candidate points require care. Let $g$ denote the distance between the two vertices of $E_k$ and $F_k$ that face each other, and let $\rho_E$ and $\rho_F$ denote the radii of curvature of the two ellipses at these vertices, which equal $\beta^2/\alpha$ for an ellipse with the semi-axes $\alpha\ge\beta$. For the problems of section~5.6 with $n_k=256$, the gap $g$ is smaller than these radii by two to four orders of magnitude. Points that are equispaced in the angle $t$ of the parametrization $c+\alpha\cos t+\mathrm{i}\beta\sin t$ have a distance of $2\pi\beta/N$ near the vertices, which for $N=512$ is between $8$ and $80$ times the gap. A rational function that is small on such candidate points is not small on the boundary between them. We therefore use the $512$ equispaced points together with points that are graded geometrically toward the two facing vertices, namely ten points per decade of the angular distance to the vertex between $10^{-8}$ and $\pi$, on either side of the vertex. Table~5 and \cref{sec:sm_shifts} show that the accuracy of the sweep depends on this grading.

The small gap also limits what any choice of shifts can achieve on the two sets. For $\alpha\ge\beta$, the osculating discs at the two facing vertices are contained in the ellipses, the Zolotarev numbers are monotone with respect to set inclusion, and for two disjoint discs they are known explicitly, since a M\"obius transformation maps the exterior of the two discs to an annulus~\cite{gonchar1969zolotarev}. This gives
\begin{equation}\label{eq:discbound}
Z_l(E_k,F_k)\ge e^{-l\omega},\qquad \cosh\omega=1+\frac{(\rho_E+\rho_F)\,g}{\rho_E\rho_F}+\frac{g^2}{2\rho_E\rho_F}.
\end{equation}
If all $A_k$ are equal and $k=d/2$, then $\omega\approx4(\alpha/\beta)\kappa_1^{-1/2}$, where $\kappa_1$ denotes the ratio of the end points of the real extent of $\fov(A_1)$. Hence, $\eta(r;E_k,F_k)\le\eshift$ requires at least $\tfrac14(\beta/\alpha)\kappa_1^{1/2}\log(1/\eshift)$ shifts. This number grows like $\kappa_1^{1/2}$, in contrast to the logarithmic growth for two intervals. For $\kappa_1=2.7\times10^4$ and $\eshift=10^{-12}$, it is $114$ for $\beta/\alpha=0.1$ and $568$ for $\beta/\alpha=0.5$. The selection described above returns fewer shifts than this number when $\beta/\alpha\ge0.1$, as shown in \cref{tab:ellipse}, so the selected rational functions have $\eta(r;E_k,F_k)>\eshift$ on the whole sets. The same bound limits the quantities $\zeta_k$ in \cref{thm:explicit}, since $\zeta_k\ge Z_{l_k}(E_k,F_k)\ge e^{-l_k\omega}$. For the numbers of shifts in \cref{tab:ellipse}, this gives $\zeta_k\ge3\times10^{-11}$ for $\beta/\alpha=0.1$, $\zeta_k\ge10^{-5}$ for $\beta/\alpha=0.25$, and $\zeta_k\ge10^{-3}$ for $\beta/\alpha=0.5$. With the prefactors of \cref{sec:app_proof}, the explicit bound \cref{eq:nonnormal} is then more than three orders of magnitude above the observed errors for $\beta/\alpha=0.1$, and it exceeds one for $\beta/\alpha=0.5$. Nevertheless, the sweeps in Table~5 and \cref{sec:sm_sweeps} reach residuals of order $10^{-10}$ with these shifts for both aspect ratios, for smooth right-hand-sides (RHSs) as well as for RHSs with random TT cores. An explanation of this accuracy is an open question.

\section{Test problems}
\label{sec:sm_problems}

We first complete the definitions of the five test problems of Table~2. Unless stated otherwise, the RHSs are sums of two or three separable Gaussians $\prod_k\exp(-(x_k-c_k)^2/w^2)$ with random centers $c_k$.
\begin{itemize}[leftmargin=*]
\item \textbf{Poisson}, with $d=8$ and $n_k=16$ in Table~2. The matrices $A_k$ are one-dimensional finite difference Laplacians with Dirichlet boundary conditions on $n$ interior grid points, for which $\kappa_1\approx4(n+1)^2/\pi^2$. This gives $\kappa_1\approx1.2\times10^2$ for $n=16$, $1.1\times10^5$ for $n=512$, and $6.8\times10^6$ for $n=4096$. The domain is the box $(0,\ell_1)\times\cdots\times(0,\ell_d)$, where the side lengths $\ell_k$ take the values $1$, $1.25$, $1.5$, and $1.75$ periodically in $k$. The RHS is a sum of two separable functions, so $R_k=2$. With $s=x_k/\ell_k$, the factor of term $t\in\{1,2\}$ in dimension $k$ is one of $\sin^{t}(t\pi s)$, a Gaussian $\exp(-(s-c)^2/w^2)$ with a random center $c\in[0.2,0.8]$ and a random width $w\in[0.08,0.28]$, and $s^t(1-s)\cos(k\pi s)$, chosen cyclically in $t+k$, and every factor is normalized on the grid.
\item \textbf{Harmonic}, with $d=12$ and $n_k=32$. We solve $(E-H)x=f$ for the quantum harmonic oscillator $H=\sum_{k=1}^{d}\bigl(-\tfrac12\partial_{x_k}^2+\tfrac12\omega_k^2x_k^2\bigr)$ with frequencies $\omega_k=0.8+0.4(k-1)/(d-1)$, discretized by finite differences on $(-8,8)^d$. The energy $E=\tfrac14\sum_k\omega_k$ is half of the ground state energy, and it is distributed evenly over the dimensions, so that $A_k=-(H_k-(E/d)I)$. The widths of the two Gaussians are $w=1.5$ and $w=1$.
\item \textbf{OU}, with $d=8$ and $n_k=64$. We solve the resolvent equation $(\mathcal{L}-I)p=f$ for the Fokker--Planck operator $\mathcal{L}p=\sum_{k=1}^{d}\bigl(D_k\partial_{x_k}^2p+\theta_k\partial_{x_k}(x_kp)\bigr)$ of an Ornstein--Uhlenbeck process with $\theta_k=0.5+0.1(k-1)$ and $D_k=1+0.05(k-1)$, discretized by central differences on $(-6,6)^d$. The matrices $A_k$ are non-symmetric with a real spectrum, and they are symmetrizable by a diagonal scaling. The widths of the two Gaussians are $w=1$ and $w=0.7$.
\item \textbf{Heat step}, with $d=10$, $n_k=64$, and $R_k=3$. This is one step of the implicit Euler method with step size $\delta t=10^{-2}$ for the heat equation on the unit cube, so that $A_k$ is the finite difference Laplacian minus $(d\,\delta t)^{-1}I$. The widths of the three Gaussians are $w=0.12$, $0.18$, and $0.1$.
\item \textbf{Graph}, with $d=4$ and $n_k=1000$. Here, $A_k=-(L_k+\tfrac12I)$, where $L_k$ is the weighted Laplacian of the symmetrized graph of the eight nearest neighbors of $1000$ random points in the unit square, with Gaussian weights and a different set of points for every $k$. The matrices have an unstructured sparsity pattern. The two terms of the RHS are Gaussians of a smooth function of the coordinates of the points.
\end{itemize}
The non-normal problems with central differences and the Poisson problems with two- and three-dimensional operators are defined in section~5.1, and the upwind discretization is defined in \cref{sec:sm_twod}. The RHSs of the non-normal problems are sums of two separable Gaussians with random centers in $[0.3,0.7]$ and the widths $w=0.1$ and $w=0.15$. For the two-dimensional operators, $A_k$ is the five-point Laplacian on an $m\times m$ grid of the rectangle $(0,\ell_k)\times(0,1)$ with $\ell_k=1+0.25\,((k-1)\bmod 4)$. The RHS has $R_k=2$, and its two factors in dimension $k$ are a Gaussian $\exp(-((x-c_1\ell_k)^2+(y-c_2)^2)/w^2)$ with random $c_1,c_2\in[0.25,0.75]$ and $w\in[0.1,0.25]$, and $\sin(2\pi x/\ell_k)\sin^2(\pi y)$. For the three-dimensional operators, $A_k$ is the seven-point Laplacian on an $m^3$ grid of the box with the side lengths $\ell_{k,j}=1+0.25\,((k+j-2)\bmod 4)$ for $j=1,2,3$. The two factors are a Gaussian with a random center, whose relative coordinates are in $[0.25,0.75]$, and a width in $[0.12,0.24]$, and $\sin(\pi x/\ell_{k,1})\sin^2(2\pi y/\ell_{k,2})\,(z/\ell_{k,3})(1-z/\ell_{k,3})$. Every factor is normalized on the grid.

\section{Dimension, accuracy, and TT ranks}
\label{sec:sm_spd}

\subsection{Shifts and cross-ratios}
\label{sec:sm_shifts_spd}

\begin{figure}[htb]
\centering
\includegraphics[width=\textwidth]{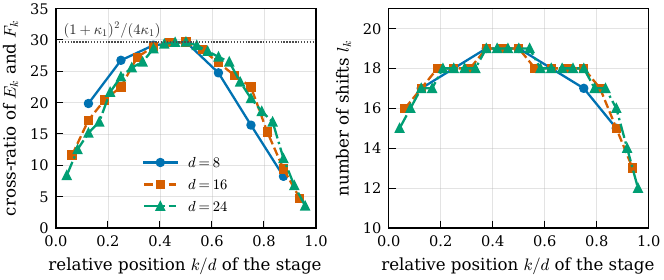}
\caption{Cross-ratios of $E_k$ and $F_k$ (left) and number of shifts $l_k$ (right) of all stages for the Poisson problem with $n_k=16$ at $\eshift=10^{-12}$, against the relative position of the stage. The dotted line is the bound of Lemma~4.5.}
\label{fig:crossratio}
\end{figure}

\Cref{fig:crossratio} shows the cross-ratios of $E_k$ and $F_k$ and the number of shifts of all stages for the Poisson problem with $n_k=16$ and $d=8$, $16$, and $24$, against the relative position $k/d$ of the stage. The three profiles nearly coincide, so they depend on the position of the stage in the tensor train and not on the number of dimensions.

\subsection{Stage errors}
\label{sec:sm_stage_errors}

The per-stage quantities of the analysis, such as the Galerkin approximations $x^{(k)}$, the stage solutions $\widehat X_k$, and the constants $C_0$ and $\gamma$, are not available in the solver, since they are not formed explicitly. To verify them, we use a second implementation of Algorithm~3.1 for small problems, which stores all tensors as full arrays and uses dense linear algebra, with the same shifts and the same truncation rule. We refer to it as the dense implementation. It reproduces the stage equations \textup{(3.1)} exactly, and it confirms Proposition~4.1 numerically, since the increments $x^{(k-1)}-x^{(k)}$ satisfy the Pythagorean identity \textup{(4.2)} to five digits, which is the rounding level for errors of relative size $10^{-12}$ that are formed as differences in double precision.

\Cref{tab:stages} shows the quantities that enter Theorems~4.2 and~4.4 for each stage of a Poisson problem with $d=4$ and $n_k=16$, obtained with the dense implementation of the sweep. The relative error of the fADI iterate of each stage agrees with the Zolotarev number $Z_{l_k}(E_k,F_k)$ within a factor of two. The increments $\norm{x^{(k-1)}-x^{(k)}}_L$, relative to $\norm{x}_L$, are between $0.3$ and $6$ times the Zolotarev numbers, where the excess in the first two stages is the truncation term of Theorem~4.4, and the accumulated error is $3.0\times10^{-12}$, so the increments add without amplification. The truncation loss $\norm{\left(I-Q_kQ_k\tr\right)\widehat X_k^{(l_k)}}_F/\norm{\widehat X_k^{(l_k)}}_F$ is below the tolerance at every stage, and the constant $C_0$ in \textup{(4.4)} is between $3$ and $5$. The dense implementation gives the same picture for a second Poisson problem with $d=5$ and $n_k=8$, where $C_0$ is between $4.2$ and $7.5$ over the four stages.

\begin{table}[htb]
\centering\small
\caption{Per-stage quantities for the Poisson problem with $d=4$ and $n_k=16$ at $\eshift=\tol=10^{-12}$, computed with the dense implementation. The last two columns are the increment $\norm{x^{(k-1)}-x^{(k)}}_L/\norm{x}_L$ and the error $\norm{x-x^{(k)}}_L/\norm{x}_L$. The final relative $2$-norm error is $1.1\times10^{-12}$.}
\label{tab:stages}
\setlength{\tabcolsep}{3pt}\footnotesize
\begin{tabular}{cccccccc}
\toprule
$k$ & $l_k$ & $Z_{l_k}$ & fADI error & truncation loss$/\tol$ & $C_0$ & increment & error\\
\midrule
1 & 19 & $1.9\times10^{-13}$ & $1.4\times10^{-13}$ & 0.24 & 4.5 & $1.2\times10^{-12}$ & $1.2\times10^{-12}$\\
2 & 18 & $5.8\times10^{-13}$ & $4.3\times10^{-13}$ & 0.95 & 4.4 & $2.8\times10^{-12}$ & $3.0\times10^{-12}$\\
3 & 16 & $8.3\times10^{-13}$ & $6.6\times10^{-13}$ & 0.13 & 3.2 & $2.5\times10^{-13}$ & $3.0\times10^{-12}$\\
\bottomrule
\end{tabular}
\end{table}

\subsection{TT ranks}
\label{sec:sm_ranks}

\begin{figure}[htb]
\centering
\includegraphics[width=\textwidth]{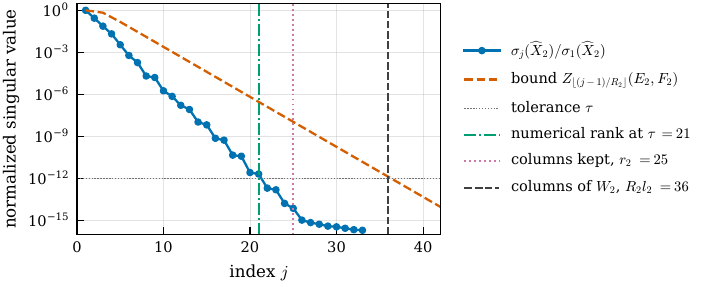}
\caption{Normalized singular values of the stage solution $\widehat X_2$ for the Poisson problem with $d=4$ and $n_k=16$ at $\eshift=\tol=10^{-12}$, and the bound of Theorem~4.6 with the Zolotarev numbers of the stage. The vertical lines mark the numerical rank at the tolerance, the number of columns kept by the pivoted QR factorization, and the number of columns of $W_2$.}
\label{fig:singular}
\end{figure}

\Cref{fig:singular} shows the singular values of the stage solution $\widehat X_2$ for the Poisson problem with $d=4$ and $n_k=16$, computed with the dense implementation, together with the bound $\sigma_{R_kj+1}(\widehat X_k)\le Z_j(E_k,F_k)\,\sigma_1(\widehat X_k)$ that underlies Theorem~4.6. The singular values decay geometrically, and their rate in the exponent is about $1.6$ times the rate of the bound. Hence, the numerical rank of $\widehat X_2$ at the tolerance $\tol$ is $21$, while $W_2$ has $R_2l_2=36$ columns, and the pivoted QR factorization keeps $r_2=25$ of them.

We also compare the largest TT ranks after rounding with those of two further reference methods with the rounding tolerance $10^{-12}$, namely an exponential sum approximation of $\cA^{-1}$ with $193$ terms~\cite{grasedyck2004existence} and a TT-GMRES method preconditioned with an exponential sum of $17$ terms~\cite{dolgov2013ttgmres}. Both return the ranks of TT-fADI in Table~2 for the Poisson, harmonic, and OU problems. For the heat step, they return $36$ and $39$, and for the graph problem $15$ and $16$, compared to $41$ and $15$ for TT-fADI. Their residuals for the heat step are $6.3\times10^{-11}$ and $1.9\times10^{-11}$, compared to $1.0\times10^{-10}$ for TT-fADI.

\section{Parallel performance}
\label{sec:sm_parallel}

This section reports results that complement section~5.5, namely the effect of the placement of the processes, the comparison of the group layouts, and the throughput of one node.

\paragraph{Placement of the processes} In the runs of Figure~2, the $P$ processes are distributed evenly over the four nodes of the allocation. When the processes are instead packed on $\lceil P/128\rceil$ full nodes, the runtimes on $512$ processes are unchanged, and those for $16\le P\le256$ are larger by a factor of up to $1.8$ for the three larger problems, for example $7.3$ instead of $4.0$ seconds for $n_k=256^2$ on $128$ processes. The reason is the saturation of the memory bandwidth of fully occupied nodes, which we quantify at the end of this section.

\paragraph{Group layouts} We describe a run by the number of process groups $g$ and the number of processes $p$ per group, written as $g\times p$, so that $P=gp$. \Cref{tab:groups} reports the runtime and the peak memory per process for different group sizes at a fixed number of processes, which section~5.5 summarizes for $m=64$. For the smaller problem with $m=48$, where one process per group is feasible, the runtime grows with the group size, by $11\%$, $20\%$, and $72\%$ for groups of $4$, $16$, and $64$ processes, while the memory per process decreases from $1.6$ to $0.16$~GB. Hence, the larger the factorizations, the smaller the price of distributing them. For $m=64$ on $32$ nodes, the layout $256\times16$ takes $29.5$ seconds, and the layout $512\times8$ takes $25.0$ seconds, which is the time reported in section~5.5.

\begin{table}[htb]
\centering\small
\caption{Runtime in seconds and peak memory per process for different group layouts $g\times p$ at a fixed number of processes, for three-dimensional operators with $d=3$ and $\eshift=\tol=10^{-8}$. The $128$ processes occupy one full node, and the $512$ processes occupy four full nodes.}
\label{tab:groups}
\begin{tabular}{lcccc}
\toprule
 & \multicolumn{2}{c}{$n_k=48^3$, $128$ processes} & \multicolumn{2}{c}{$n_k=64^3$, $512$ processes}\\
processes per group & time & memory & time & memory\\
\midrule
1 & 60.0 & 1.6~GB & out of memory & 5.3~GB\\
4 & 66.7 & 0.64~GB & 121.0 & 3.0~GB\\
16 & 72.2 & 0.28~GB & 122.5 & 2.2~GB\\
64 & 103.2 & 0.16~GB & 160.1 & 0.5~GB\\
\bottomrule
\end{tabular}
\end{table}

\paragraph{Throughput of one node} To quantify the saturation of the memory bandwidth, we measure the number of factorizations that one node completes per second for $m=64$, for different group layouts and different numbers of active processes. A fully occupied node completes between $1.0$ and $1.25$ factorizations per second for all layouts between $32\times4$ and $8\times16$, whereas $128$ independent processes at the serial speed of $27.2$ seconds per factorization would complete $4.7$ per second. A node with only $32$ active processes already reaches $70\%$ of the throughput of the full node. Hence, the sparse factorizations are limited by the memory bandwidth of the node and not by the number of cores, the time of $423$ seconds on one node already contains this saturation, and the number of nodes is the relevant parameter for the scalability of the method.

\section{Non-normal problems}
\label{sec:sm_nonnormal}

This section contains the experiments for the non-normal problems of section~5.6. These are the convection--diffusion problems.

\subsection{A single Sylvester equation}
\label{sec:sm_twod}

We first consider a single Sylvester equation $A_1X+XA_2\tr=UG\tr$ with $n=256$, which corresponds to one stage of the sweep. Besides the central difference discretization, we use first-order upwind differences for the convection term. In this case, $A_k$ is the tridiagonal Toeplitz matrix with diagonal entries $-(2\epsilon_k/h^2+b_k/h)$, superdiagonal entries $\epsilon_k/h^2$, and subdiagonal entries $\epsilon_k/h^2+b_k/h$. Its field of values is the ellipse with center $-(2\epsilon_k/h^2+b_k/h)$ and aspect ratio $\beta/\alpha=\Pe/(2+\Pe)$, and we use the mesh P\'eclet number $\Pe=20$, for which $\beta/\alpha=0.91$.

\Cref{tab:twod} compares the residuals of the fADI iterate \textup{(2.9)} and of the Galerkin approximation on the two-sided space spanned by the same real shifts. With shifts for the spectral intervals, both fail for $\Pe=1$ and for the upwind discretization, since the spectrum does not describe the operator. With shifts for the real projections of the fields of values, the Galerkin approximation is three to five orders of magnitude more accurate than the fADI iterate.

\begin{table}[htb]
\centering\small
\caption{Relative residuals for the two-dimensional convection--diffusion problem with $n=256$ and real shifts. The last three rows are the upwind discretization.}
\label{tab:twod}
\begin{tabular}{llccc}
\toprule
$\Pe$ & intervals for the shifts and $\eshift$ & shifts & fADI iterate & Galerkin approximation\\
\midrule
0.2 & spectrum, $10^{-12}$ & 22 & $6.8\times10^{-2}$ & $2.0\times10^{-5}$\\
0.2 & spectrum, $10^{-16}$ & 29 & $6.3\times10^{-4}$ & $1.3\times10^{-8}$\\
0.2 & field of values, $10^{-12}$ & 34 & $1.0\times10^{-4}$ & $2.8\times10^{-8}$\\
0.2 & field of values, $10^{-16}$ & 45 & $1.4\times10^{-6}$ & $3.6\times10^{-11}$\\
1 & spectrum, $10^{-12}$ & 13 & $0.95$ & $2.0$\\
1 & field of values, $10^{-12}$ & 34 & $2.8\times10^{-2}$ & $3.6\times10^{-6}$\\
1 & field of values, $10^{-16}$ & 45 & $3.5\times10^{-3}$ & $1.9\times10^{-8}$\\
20 & spectrum, $10^{-12}$ & 9 & $0.98$ & $5.8$\\
20 & field of values, $10^{-12}$ & 34 & $4.6\times10^{-2}$ & $2.3\times10^{-5}$\\
20 & field of values, $10^{-16}$ & 45 & $1.2\times10^{-2}$ & $4.7\times10^{-8}$\\
\bottomrule
\end{tabular}
\end{table}

\subsection{Galerkin approximation and fADI iterate inside the sweep}
\label{sec:sm_stages}

The behavior of \cref{tab:twod} also appears inside the sweep. For every stage, we compare two approximations of the stage solution $\widehat X_k$, which represents $x^{(k-1)}$ by Proposition~4.1. The first one is the fADI iterate of the stage equation, and the second one is the Galerkin approximation $x^{(k)}$ on the stage space. \Cref{tab:nonnormal} reports their errors for two small convection--diffusion problems with real shifts, computed with the dense implementation of \cref{sec:sm_stage_errors}. Both errors are relative to the stage solution and are measured in the same norm, as defined in the caption. The Zolotarev numbers of the two stages are $8.8\times10^{-13}$ and $9.3\times10^{-13}$, and the first stage space is a proper subspace in both problems.

For $\Pe=1$, the fADI iterate has a relative error of $7.8\times10^{-5}$ and $6.9\times10^{-5}$ in the two stages, which is eight orders of magnitude above the Zolotarev numbers. The Galerkin approximation on the same stage space is more accurate by four orders of magnitude. For $\Pe=0.2$, the fADI iterate is less accurate than the Galerkin approximation by factors of about $35$ and $70$. This is the content of \cref{lem:free}. The stage space only depends on the poles, the Galerkin approximation is quasi-optimal in it, and the fADI iterate is penalized by its zeros. The error of the Galerkin approximation exceeds the tolerance by a factor of up to $10$ for $\Pe=0.2$ and up to $5\times10^3$ for $\Pe=1$, and \cref{sec:sm_trunc} shows that this is due to the truncation.

\begin{table}[htb]
\centering\footnotesize
\caption{Per-stage quantities for convection--diffusion problems with $d=3$, $n_k=64$, real shifts, and $\eshift=\tol=10^{-12}$, computed with the dense implementation. The fADI error is $\norm{\widehat X_k-\widehat X_k^{(l_k)}}_F/\norm{\widehat X_k}_F$ for the iterate before the truncation, and the Galerkin error is the increment $\norm{x^{(k-1)}-x^{(k)}}_2/\norm{x^{(k-1)}}_2$. The truncation loss and $C_0$ are defined as in \cref{sec:sm_stage_errors}. Each entry lists the values for the stages $k=1$ and $k=2$.}
\label{tab:nonnormal}
\setlength{\tabcolsep}{3pt}
\begin{tabular}{lcccc}
\toprule
problem & fADI error & Galerkin error & loss$/\tol$ & $C_0$\\
\midrule
$\Pe=0.2$ & $3.4\times10^{-10}$, $7.3\times10^{-11}$ & $9.7\times10^{-12}$, $1.0\times10^{-12}$ & 9.6, 0.88 & 67, 13\\
$\Pe=1$ & $7.8\times10^{-5}$, $6.9\times10^{-5}$ & $2.8\times10^{-9}$, $5.1\times10^{-9}$ & 2000, 720 & $1.6\times10^4$, $1.0\times10^4$\\
\bottomrule
\end{tabular}
\end{table}

The difference is also visible in complete sweeps of the solver. \Cref{tab:seq} considers three convection--diffusion problems with $\Pe=0.2$ and real Zolotarev shifts for the real projections of the fields of values. It compares Algorithm~3.1 with a sweep that runs the recurrence \textup{(2.8)} at every stage and takes the last two cores from the fADI iterate instead of the Galerkin projection \textup{(3.6)}, as in~\cite{shi2021compressibility}. Both sweeps use the same shifts. The residual of the sweep with the fADI iterate is larger by factors of $3.3$, $18$, and $64$, and this sweep requires $30\%$ to $46\%$ more sparse solves. The additional solves arise because the truncation of the recurrence columns keeps larger ranks before the final rounding, $35$, $55$, $57$, and $61$ instead of $30$, $41$, $41$, and $43$ for $d=6$, so that the matrices $\widehat A_{k-1}$ of the later stages are larger and every shift requires more sparse solves. For both sweeps, the residual grows with $d$ and $n_k$. \Cref{sec:sm_trunc} examines the sources of this growth, and the complex shifts of \cref{sec:sm_shifts} remove it.

\begin{table}[htb]
\centering\small
\caption{Sweeps with real Zolotarev shifts for the real projections of the fields of values at $\eshift=\tol=10^{-12}$ for convection--diffusion problems with $\Pe=0.2$: relative residual, largest TT rank after rounding, and number of sparse solves of Algorithm~3.1 and of the sweep that takes the cores from the fADI iterate, and the ratio of the two residuals.}
\label{tab:seq}
\begin{tabular}{ccccccccc}
\toprule
 & & \multicolumn{3}{c}{Algorithm~3.1} & \multicolumn{3}{c}{fADI iterate} & \\
\cmidrule(lr){3-5}\cmidrule(lr){6-8}
$d$ & $n_k$ & residual & rank & solves & residual & rank & solves & ratio\\
\midrule
4 & 64 & $3.5\times10^{-10}$ & 25 & 1350 & $1.2\times10^{-9}$ & 25 & 1792 & 3.3\\
8 & 128 & $9.0\times10^{-8}$ & 42 & 4486 & $1.6\times10^{-6}$ & 44 & 5853 & 18\\
6 & 256 & $1.8\times10^{-6}$ & 41 & 3506 & $1.2\times10^{-4}$ & 48 & 5113 & 64\\
\bottomrule
\end{tabular}
\end{table}

\subsection{Truncation constant}
\label{sec:sm_trunc}

Theorem~4.4 assumes that the truncation constant $C_0$ in \textup{(4.4)} is moderate. For SPD problems, this holds, since \cref{sec:sm_stage_errors} reports values between $3$ and $8$ and a truncation loss below the tolerance. This subsection examines the same two quantities for the convection--diffusion problems of \cref{tab:nonnormal}, which use real shifts.

For these problems, both quantities are large. The constant $C_0$ is $67$ and $13$ in the two stages for $\Pe=0.2$, and it is of order $10^4$ for $\Pe=1$. The truncation loss reaches $9.6\,\tol$ and $2\times10^3\,\tol$, which is within the bound $c_{\mathrm{qr}}C_0\,\tol$ of \textup{(4.3)}. Hence, the truncation at the tolerance $\tol$ is not accurate for these problems, and it limits the accuracy of the Galerkin approximation.

We confirm this with two further tests. First, for $\Pe=1$ and $n_k=64$, we compute the distance of the stage solution $\widehat X_1$ to the space that the pivoted QR factorization keeps at different thresholds. This distance decreases from $2.5\times10^{-9}$ at the threshold $10^{-12}$ to $1.2\times10^{-12}$ at the threshold $10^{-15}$, while the rank only increases from $27$ to $32$. Hence, the untruncated stage space is accurate, and the loss is caused by the truncation. Second, we run the solver for the three problems of \cref{tab:seq} with the shift tolerance $\eshift=10^{-12}$ and the truncation tolerance $\tol=10^{-15}$. The residual decreases from $3.5\times10^{-10}$ to $1.6\times10^{-12}$ for $d=4$, from $9.0\times10^{-8}$ to $4.3\times10^{-9}$ for $d=8$, and from $1.8\times10^{-6}$ to $1.0\times10^{-7}$ for $d=6$. Hence, the truncation with a large constant $C_0$ accounts for a part of the growth of the residual with real shifts in \cref{tab:seq}, and for all of it for $d=4$. For the two larger problems, the rest of the growth is not removed by a smaller truncation tolerance. When the shift tolerance is lowered to $\eshift=10^{-16}$ as well, it decreases to $8.4\times10^{-10}$ and $1.9\times10^{-8}$, which for $d=6$ is still fifty times the residual with complex shifts in Table~5. Hence, the rest responds to the shifts and not to the truncation, and we attribute it to the real shifts, which ignore the imaginary extent of the fields of values.

The dense implementation is restricted to real shifts, so we do not report $C_0$ for the complex shifts of \cref{sec:sm_shifts}. \Cref{sec:sm_sweeps} shows that the truncation loss of this subsection does not occur with them.

\subsection{Complex shifts}
\label{sec:sm_shifts}

This subsection examines the selection of the Leja--Bagby points described in \cref{sec:app_shifts}. \Cref{tab:ellipse} considers the ellipses $E_k=k\,\fov(A_1)$ and $F_k=-(d-k)\,\fov(A_1)$ of the middle stage with $\kappa_1=2.7\times10^4$, which corresponds to $n_k=256$, for several aspect ratios. For each of the two candidate sets, it lists the number of shifts at which the stopping test with $\eshift=10^{-12}$ is met on the candidate points, and the value $\eta(r;E_k,F_k)$ in \cref{eq:ratio} of the selected rational function $r$ on the ellipses themselves, which we evaluate on a boundary that is ten times finer than any candidate set. The first row is the lower bound for the number of shifts that follows from \eqref{eq:discbound}. As explained in \cref{sec:app_shifts}, these numbers are independent of $d$.

\begin{table}[htb]
\centering\small
\caption{Leja--Bagby shifts for the ellipses $E_k=k\,\fov(A_1)$ and $F_k=-(d-k)\,\fov(A_1)$ with $\kappa_1=2.7\times10^4$ and $k=d/2$ at $\eshift=10^{-12}$. For each candidate set, the rows give the number of selected shifts and the value $\eta(r;E_k,F_k)$ in \cref{eq:ratio} of the selected rational function $r$ on the two ellipses. The lower bound is the number of shifts that \eqref{eq:discbound} requires for $\eta(r;E_k,F_k)\le10^{-12}$. For $\beta/\alpha=0$, the entry in parentheses is the number of Zolotarev shifts that the sufficient condition \textup{(2.7)} gives for the two intervals, which is not a lower bound.}
\label{tab:ellipse}
\begin{tabular}{lcccccc}
\toprule
aspect ratio $\beta/\alpha$ & 0 & 0.05 & 0.10 & 0.25 & 0.50 & 1.00\\
\midrule
lower bound & (35) & 57 & 114 & 284 & 568 & 1136\\
equispaced, shifts & 32 & 48 & 52 & 60 & 70 & 86\\
equispaced, $\eta(r;E_k,F_k)$ & $6\times10^{-5}$ & $0.2$ & $2$ & $10$ & $40$ & $100$\\
graded, shifts & 42 & 82 & 100 & 118 & 140 & 160\\
graded, $\eta(r;E_k,F_k)$ & $3\times10^{-13}$ & $4\times10^{-8}$ & $4\times10^{-4}$ & $0.1$ & $0.5$ & $0.8$\\
\bottomrule
\end{tabular}
\end{table}

With the equispaced candidates, the stopping test is met with fewer shifts than \textup{(2.7)} gives for the two intervals, and the selected rational function is not small on the ellipses for any positive aspect ratio. With the graded candidates, the number of shifts increases by a factor between $1.3$ and $2$. The value $\eta(r;E_k,F_k)$ is small for the intervals and for $\beta/\alpha=0.05$, and it increases to order one for $\beta/\alpha\ge0.25$, where the number of selected shifts is far below the lower bound. Hence, for the larger aspect ratios, neither candidate set provides a rational function that is small on the fields of values, and the lower bound shows that this would require several hundred shifts.

To see what the graded candidates achieve instead, we evaluate $\eta$ for the selected rational functions on smaller sets. Let $E_k^{(s)}$ and $F_k^{(s)}$ denote the ellipses with the foci of $E_k$ and $F_k$ and with the imaginary semi-axes $s\beta$ for $0\le s\le1$, so that $s=1$ gives the fields of values and $s=0$ gives the spectral intervals. For the tridiagonal Toeplitz matrices of section~5.1, the diagonal similarity $D^{-1}A_kD$ with $D=\mathrm{diag}(\delta,\delta^2,\dots,\delta^{n_k})$ multiplies the two off-diagonal entries by $\delta$ and $\delta^{-1}$, so the field of values of $D^{-1}A_kD$ is an ellipse with the same foci as $\fov(A_k)$, and $E_k^{(s)}$ and $F_k^{(s)}$ are the sets \cref{eq:EFfov} for these matrices, where $\delta$ depends on $s$. \Cref{tab:inner} shows that $\eta\big(r;E_k^{(s)},F_k^{(s)}\big)$ decreases rapidly with $s$. With the graded candidates, it is below $10^{-8}$ for $s=0.75$ and at most $10^{-11}$ on the spectral intervals, for all aspect ratios. With the equispaced candidates, it is between $2\times10^{-8}$ and $2\times10^{-5}$ for $s=0.75$ and $\beta/\alpha\le0.5$, and for $\beta/\alpha=0.1$ it reaches only $5\times10^{-9}$ on the spectral intervals. Hence, the graded candidates provide rational functions that are small on sets slightly smaller than the fields of values, and the equispaced candidates do not. This observation does not give an error bound for non-normal operators, since the condition number of $D$ grows like $\delta^{-(n_k-1)}$, and it enters with the power $k$ for the Kronecker sum $A_{\le k}$. For $n_k=256$, the smallest value of $\kappa(D)^2\,\eta\big(r;E_k^{(s)},F_k^{(s)}\big)$ over $s$ is $10^{-5}$, $2\times10^{-2}$, and $0.2$ for $\beta/\alpha=0.1$, $0.25$, and $0.5$ with the graded candidates. This agrees with the behavior of the fADI iterate, which is not accurate with these shifts, as we report next.

\begin{table}[htb]
\centering\small
\caption{Values $\eta\big(r;E_k^{(s)},F_k^{(s)}\big)$ in \cref{eq:ratio} for the rational functions $r$ selected in \cref{tab:ellipse}, where $E_k^{(s)}$ and $F_k^{(s)}$ are the confocal ellipses with the imaginary semi-axes $s\beta$. The column $s=1$ repeats the values on the fields of values, and $s=0$ are the spectral intervals.}
\label{tab:inner}
\setlength{\tabcolsep}{4pt}
\begin{tabular}{lccccccc}
\toprule
candidates & $\beta/\alpha$ & $s=1$ & $0.95$ & $0.9$ & $0.75$ & $0.5$ & $0$\\
\midrule
graded & 0.10 & $4\times10^{-4}$ & $9\times10^{-7}$ & $7\times10^{-8}$ & $1\times10^{-9}$ & $3\times10^{-11}$ & $9\times10^{-12}$\\
 & 0.25 & $0.1$ & $9\times10^{-5}$ & $4\times10^{-6}$ & $6\times10^{-9}$ & $3\times10^{-11}$ & $3\times10^{-12}$\\
 & 0.50 & $0.5$ & $2\times10^{-4}$ & $2\times10^{-6}$ & $6\times10^{-10}$ & $2\times10^{-12}$ & $2\times10^{-13}$\\
 & 1.00 & $0.8$ & $1\times10^{-4}$ & $6\times10^{-7}$ & $1\times10^{-10}$ & $1\times10^{-12}$ & $6\times10^{-14}$\\
\midrule
equispaced & 0.10 & $2$ & $3\times10^{-2}$ & $3\times10^{-3}$ & $2\times10^{-5}$ & $1\times10^{-7}$ & $5\times10^{-9}$\\
 & 0.25 & $10$ & $2\times10^{-2}$ & $5\times10^{-4}$ & $5\times10^{-7}$ & $1\times10^{-9}$ & $6\times10^{-11}$\\
 & 0.50 & $40$ & $4\times10^{-3}$ & $6\times10^{-5}$ & $2\times10^{-8}$ & $8\times10^{-11}$ & $6\times10^{-12}$\\
 & 1.00 & $100$ & $6\times10^{-4}$ & $3\times10^{-6}$ & $3\times10^{-10}$ & $1\times10^{-12}$ & $3\times10^{-14}$\\
\bottomrule
\end{tabular}
\end{table}

Before we turn to the sweep, we test the two candidate sets on the single Sylvester equation of \cref{sec:sm_twod} with $n=256$, where we compare the Galerkin approximation and the fADI iterate as in \cref{tab:twod}. Both candidate sets lead to accurate Galerkin approximations. With the equispaced candidates, the selection returns $52$, $68$, and $84$ shifts for $\Pe=0.2$, $\Pe=1$, and the upwind discretization, and the residuals of the Galerkin approximation are $2.4\times10^{-11}$, $1.9\times10^{-11}$, and $1.8\times10^{-11}$. With the graded candidates, it returns $98$, $134$, and $158$ shifts, and the residuals are $6.9\times10^{-11}$, $1.6\times10^{-11}$, and $8.6\times10^{-12}$. In contrast to \cref{tab:twod}, a residual of this size is reached at $\eshift=10^{-12}$. The fADI iterate with the same shifts is not accurate. Its residuals are $2.1\times10^{-3}$, $0.16$, and $0.70$ with the equispaced candidates, and $6.0\times10^{-8}$, $5.2\times10^{-2}$, and $0.39$ with the graded candidates. This is again the difference between the two approximations described by \cref{lem:free}. Hence, the Galerkin approximation of a single equation does not distinguish the two candidate sets, and the difference only appears in sweeps over several stages, where it grows with $d$ and $n_k$, as the last column of Table~5 shows. The smoothness of the RHS plays no role here. We repeat the test with RHSs $UG\tr$ of rank two with independent standard normal entries, with three random samples for each of the three discretizations. The residuals of the Galerkin approximation with the graded candidates are between $5.5\times10^{-11}$ and $6.3\times10^{-11}$, between $1.6\times10^{-11}$ and $2.7\times10^{-11}$, and between $7.3\times10^{-12}$ and $9.8\times10^{-12}$, and those of the fADI iterate are between $4\times10^{-10}$ and $2\times10^{-9}$, between $3\times10^{-4}$ and $8\times10^{-4}$, and between $3\times10^{-3}$ and $8\times10^{-3}$.

\Cref{tab:grading} reports the residual and the number of sparse solves of the sweep for three of the problems of Table~5, as a function of the number of graded candidate points per decade. The equispaced candidates lose between six and nine orders of magnitude. Five points per decade recover most of the accuracy, and ten points per decade reach the residuals of the finer gradings in all three problems. The number of shifts, and with it the number of solves, grows with the density of the candidate points, since the stopping test is evaluated on them. We therefore use ten points per decade. We also vary the smallest angular distance of the graded points to the vertex, which is $10^{-8}$ in our default setting. When the grading ends at $10^{-2}$, the residuals of the three problems are between $5\times10^{-10}$ and $4\times10^{-4}$ for the four densities. When it ends at any distance between $10^{-3}$ and $10^{-8}$, the residuals for ten or more points per decade agree with those of \cref{tab:grading} within $15\%$. Hence, the grading has to reach an angular distance of $10^{-3}$ to the vertex.

\begin{table}[htb]
\centering\small
\caption{Relative residual and, in parentheses, number of sparse solves of the sweep with complex shifts at $\eshift=\tol=10^{-12}$ for candidate sets with different numbers of graded points per decade. The last row is the upwind discretization.}
\label{tab:grading}
\resizebox{\textwidth}{!}{%
\begin{tabular}{cccccccc}
\toprule
$\Pe$ & $d$ & $n_k$ & equispaced only & 5 per decade & 10 per decade & 20 per decade & 40 per decade\\
\midrule
0.2 & 6 & 256 & $3.2\times10^{-4}$ (3006) & $3.6\times10^{-10}$ (5728) & $3.6\times10^{-10}$ (7149) & $3.6\times10^{-10}$ (9243) & $3.6\times10^{-10}$ (11863)\\
1 & 6 & 256 & $8.2\times10^{-2}$ (4327) & $4.0\times10^{-9}$ (8516) & $9.2\times10^{-11}$ (10788) & $7.9\times10^{-11}$ (14816) & $8.3\times10^{-11}$ (22173)\\
20 & 8 & 128 & $5.1\times10^{-3}$ (7180) & $6.0\times10^{-10}$ (12163) & $6.8\times10^{-11}$ (15550) & $6.2\times10^{-11}$ (21074) & $6.2\times10^{-11}$ (30063)\\
\bottomrule
\end{tabular}}
\end{table}

\subsection{Continuity constants and the order of the dimensions}
\label{sec:sm_order}

For SPD operators, the bounds of Theorems~4.2 and~4.4 do not depend on the order in which the dimensions are processed, apart from the cross-ratios in Lemma~4.5. For non-normal operators, the order enters \textup{(4.10)} through the constants $\gamma_k$ and through the distances $\delta_k$. We first examine the constants, and then the residuals of the sweep.

We compute the continuity constant \textup{(4.9)} for $n_k=256$ and $d=3$. The operator $L$ then has $1.7\times10^7$ unknowns, so we do not form it. Since $\gamma^2$ is the largest eigenvalue of the symmetric matrix $H^{-1/2}L\tr H^{-1}LH^{-1/2}$, we estimate it with the Lanczos iteration~\cite{saad2003iterative}, in which $L$ and $L\tr$ are applied to vectors through their Kronecker structure and $H^{-1/2}$ through the eigendecompositions of the symmetric parts of the matrices $A_k$. We find $\gamma=8.24$ for $\Pe=0.2$ and $\gamma=40.9$ for $\Pe=1$, with $\kappa(H)=2.7\times10^4$. The constant $\gamma_1$ of the second stage depends on the operator that is processed first. For $\Pe=0.2$, it is $8.24$, $8.24$, and $8.19$ when this operator has the convection coefficient $b_k=1$, $1.5$, and $2$, respectively. For $\Pe=1$, it is $40.9$ in all three cases. Hence, the constants in \textup{(4.10)} are essentially independent of the order of the dimensions.

We now consider the order of the dimensions for $\Pe=0.2$, $d=6$, and $n_k=256$. Since the mesh P\'eclet number is the same in all dimensions, we have $A_k=b_kA_1$, so the fields of values of the six operators have the same shape, and their size grows with $k$. \Cref{tab:order} lists the residuals of the nine orders that section~5.6 summarizes. They differ by a factor of at most $1.7$.

\begin{table}[htb]
\centering\small
\caption{Relative residuals for the convection--diffusion problem with $\Pe=0.2$, $d=6$, and $n_k=256$ with complex shifts, for different orders of the dimensions. The operators are numbered by increasing convection coefficient $b_k$.}
\label{tab:order}
\begin{tabular}{lc}
\toprule
order of the operators & residual\\
\midrule
1, 2, 3, 4, 5, 6 & $3.6\times10^{-10}$\\
1, 2, 3, 4, 6, 5 & $3.1\times10^{-10}$\\
1, 2, 6, 5, 4, 3 & $4.2\times10^{-10}$\\
2, 3, 4, 5, 6, 1 & $3.3\times10^{-10}$\\
6, 5, 4, 3, 2, 1 & $3.6\times10^{-10}$\\
6, 1, 2, 3, 4, 5 & $5.1\times10^{-10}$\\
6, 2, 3, 4, 5, 1 & $3.8\times10^{-10}$\\
5, 1, 2, 3, 4, 6 & $3.1\times10^{-10}$\\
6, 4, 2, 1, 3, 5 & $3.2\times10^{-10}$\\
\bottomrule
\end{tabular}
\end{table}

\subsection{Random RHSs and SPD problems of the same size}
\label{sec:sm_sweeps}

The RHSs of the problems in Table~5 are smooth. To test whether the accuracy relies on this, we replace the TT cores of the RHS by cores with independent standard normal entries and $R_k=2$, for five of the problems and three random samples each. \Cref{tab:random} shows that the sweep with the graded candidates reaches residuals between $1.3\times10^{-11}$ and $9.9\times10^{-11}$, which are smaller than those for the smooth RHSs in most cases and at most $1.6$ times larger. The TT ranks of the solutions are two to three times larger. With the equispaced candidates, the residuals are between $1.6\times10^{-8}$ and $2.8\times10^{-5}$ for the four problems with $d\ge6$.

Finally, we give the reference for the statement in section~5.6 that the non-normal problems are solved as accurately as SPD problems. The residual of an SPD problem grows with its condition number, as discussed in section~5.3, so the comparison requires SPD problems of the same size. We therefore solve the problems in which $A_k$ is replaced by the one-dimensional Laplacian scaled by $b_k$, with the same sizes, the same smooth RHSs, and real Zolotarev shifts. Their residuals are $2.4\times10^{-10}$ and $8.8\times10^{-11}$ for $n_k=64$ with $d=3$ and $d=4$, $1.7\times10^{-9}$, $1.2\times10^{-9}$, and $9.7\times10^{-10}$ for $n_k=256$ with $d=3$, $4$, and $6$, and $3.4\times10^{-10}$ for $n_k=128$ with $d=8$. Hence, the residuals of the non-normal problems in Table~5 are at the level of these SPD problems or below it. They also depend on the two tolerances in the same way. For $\Pe=0.2$, $d=6$, and $n_k=256$, the residual decreases from $3.6\times10^{-10}$ to $5.2\times10^{-12}$ when the truncation tolerance is lowered to $10^{-14}$, and it does not change when the shift tolerance is lowered instead. For the SPD problem of the same size, the residual decreases from $9.7\times10^{-10}$ to $7.1\times10^{-11}$ when the truncation tolerance is lowered, and only to $9.1\times10^{-10}$ when the shift tolerance is lowered. Hence, with complex shifts, the residual is determined by the truncation tolerance as in the SPD case, and the large truncation loss of the real shifts in \cref{sec:sm_trunc} does not occur.

\begin{table}[htb]
\centering\footnotesize
\caption{Relative residuals of the sweep with complex shifts at $\eshift=\tol=10^{-12}$ for the smooth RHS and for three RHSs with random TT cores (smallest and largest value), and the largest TT rank after rounding. The last row is the upwind discretization.}
\label{tab:random}
\begin{tabular}{cccccccc}
\toprule
 & & & \multicolumn{2}{c}{smooth} & \multicolumn{3}{c}{random}\\
\cmidrule(lr){4-5}\cmidrule(lr){6-8}
$\Pe$ & $d$ & $n_k$ & graded & rank & graded & equispaced & rank\\
\midrule
0.2 & 6 & 256 & $3.6\times10^{-10}$ & 33 & $(6.8$--$9.9)\times10^{-11}$ & $3.5\times10^{-8}$--$1.1\times10^{-7}$ & 74--75\\
1 & 3 & 256 & $1.2\times10^{-10}$ & 33 & $(2.0$--$5.5)\times10^{-11}$ & $3.2\times10^{-11}$--$1.1\times10^{-10}$ & 80--81\\
1 & 8 & 128 & $6.2\times10^{-11}$ & 42 & $(1.3$--$9.6)\times10^{-11}$ & $(1.6$--$4.0)\times10^{-8}$ & 84--85\\
1 & 6 & 256 & $9.2\times10^{-11}$ & 40 & $(1.3$--$2.8)\times10^{-11}$ & $9.7\times10^{-6}$--$2.8\times10^{-5}$ & 110--111\\
20 & 8 & 128 & $6.8\times10^{-11}$ & 45 & $(1.3$--$5.0)\times10^{-11}$ & $(3.3$--$6.4)\times10^{-7}$ & 101--102\\
\bottomrule
\end{tabular}
\end{table}

\bibliographystyle{siamplain}
\bibliography{references}